\documentclass[11pt]{amsart}

\usepackage[T1]{fontenc}
\usepackage[nomath]{lmodern}

\usepackage{amsmath,amssymb,amsthm,mathtools}
\usepackage{booktabs}
\usepackage{enumitem}
\usepackage{microtype}
\usepackage[hidelinks]{hyperref}
\usepackage[nameinlink,noabbrev]{cleveref}
\usepackage{geometry}
\setlist{leftmargin=2em,itemsep=2pt,topsep=4pt}
\allowdisplaybreaks
\numberwithin{equation}{section}

\newtheorem{theorem}{Theorem}[section]
\newtheorem{proposition}[theorem]{Proposition}
\crefname{proposition}{proposition}{propositions}
\Crefname{proposition}{Proposition}{Propositions}
\newtheorem{lemma}[theorem]{Lemma}
\crefname{lemma}{lemma}{lemmas}
\Crefname{lemma}{Lemma}{Lemmas}
\newtheorem{corollary}[theorem]{Corollary}
\crefname{corollary}{corollary}{corollaries}
\Crefname{corollary}{Corollary}{Corollaries}
\theoremstyle{definition}

\crefname{definition}{definition}{definitions}
\Crefname{definition}{Definition}{Definitions}
\newtheorem{remark}[theorem]{Remark}
\crefname{remark}{remark}{remarks}
\Crefname{remark}{Remark}{Remarks}

\crefname{example}{example}{examples}
\Crefname{example}{Example}{Examples}

\newcommand{\R}{\mathbb R}
\newcommand{\Q}{\mathbb Q}
\newcommand{\Z}{\mathbb Z}
\newcommand{\C}{\mathbb C}
\newcommand{\PP}{\mathbb P}

\newcommand{\eps}{\varepsilon}
\newcommand{\one}{\mathbf 1}
\newcommand{\supp}{\operatorname{supp}}
\newcommand{\rank}{\operatorname{rank}}
\newcommand{\corank}{\operatorname{corank}}
\newcommand{\diag}{\operatorname{diag}}

\newcommand{\codim}{\operatorname{codim}}
\newcommand{\sgn}{\operatorname{sgn}}

\newcommand{\ord}{\operatorname{ord}}

\newcommand{\NF}{N_{\mathbb F}}

\title[Positive roots of fewnomial systems]{Positive roots of fewnomial systems:\\unified lower and upper bounds, and a sharp bivariate five-monomial bound}
\author{Miao Wang}
\address{State Key Laboratory of Mathematical Sciences, Academy of Mathematics and Systems Science, Chinese Academy of Sciences, Beijing, China}
\email{wangmiao25@mails.ucas.ac.cn}
\author{Jie Wang}
\address{State Key Laboratory of Mathematical Sciences, Academy of Mathematics and Systems Science, Chinese Academy of Sciences, Beijing, China}
\email{wangjie212@amss.ac.cn}

\begin{document}

\begin{abstract}
We establish three main results on the maximum number of nondegenerate positive roots of fewnomial systems consisting of $n$ equations in $n$ variables supported on $n+d+1$ joint monomials. First, for all integers $n,d\ge1$, we construct an explicit system of integer polynomials with exactly $\binom{n+d}{n}$ nondegenerate positive roots, improving the leading asymptotic coefficient of existing lower bounds for every fixed $d\ge2$. Second, for all $n\ge2$ and $d\ge0$, we prove a unified upper bound of $\tfrac32\,2^{\binom d2}n^d$ for systems with arbitrary real exponents, sharpening the uniform constant from $(e^2+3)/4$ to $3/2$ via a smooth determinantal resolution of the first Jacobian hypersurface. Third, we settle the first open case beyond circuits---two equations in two variables with five joint monomials---by proving that the sharp maximum number of nondegenerate positive roots is $8$ over $\Z$, $\Q$, and $\R$, and exhibiting an explicit integer polynomial system attaining this bound.
\end{abstract}

\maketitle

\section{Introduction}

Counting the positive solutions of sparse polynomial systems is a central problem in real algebraic geometry, with applications ranging from numerical homotopy continuation \cite{BatesSottile} and real enumerative geometry \cite{Sottile2011} to chemical reaction networks and multistationarity. Over the complex numbers, the classical B\'ezout theorem bounds the number of isolated roots in terms of total degrees, while the Bernstein--Kushnirenko theorem identifies the generic number of complex torus solutions with the mixed volume of the Newton polytopes \cite{Bernstein,Kushnirenko}. Even when the number of monomials is held fixed, both complex bounds grow arbitrarily as the exponents increase.

The positive orthant $\R_{>0}^n$ behaves in a fundamentally different way. In one variable, Descartes' rule of signs bounds the number of positive roots of a real polynomial by the number of sign variations in its coefficient sequence, and hence by one less than the number of monomials, independently of the degree. Khovanskii's fewnomial theory \cite{Khovanskii1980,Khovanskii} revealed that this phenomenon persists in every dimension: the number of nondegenerate positive solutions of a system of $n$ equations in $n$ variables admits an upper bound depending solely on $n$ and the cardinality of the joint monomial support, completely independent of the exponents. Determining the sharp dependence of this maximum root count on the dimension and support size—and constructing sparse systems that realize many positive roots—has been a driving theme in real algebraic geometry ever since; see \cite{Sottile2011} for a comprehensive account.

Formally, consider a system of $n$ equations on $\R_{>0}^n$,
\begin{equation}\label{eq:intro-system}
 f_i(x)=\sum_{j=0}^{q-1}c_{ij}x^{a_j}=0,\qquad i=1,\ldots,n,
 \qquad x^{a_j}=\exp(a_j\cdot\log x),
\end{equation}
where $a_0,\ldots,a_{q-1}\in\R^n$ are the distinct exponent vectors in the joint support, so that a monomial shared by several equations is counted once. For $\mathbb F\in\{\Z,\Q,\R\}$, let $\NF(n,q)$ denote the supremum of the number of distinct nondegenerate positive roots (those at which the Jacobian has rank $n$) over all systems \eqref{eq:intro-system} with exactly $q$ joint monomials and all coefficients and exponents in $\mathbb F$, where in the integer case the exponents are required to be nonnegative. Write $N=N_{\R}$. Clearly $N_{\Z}(n,q)\le N_{\Q}(n,q)\le N_{\R}(n,q)$.

When $q\ge n+1$, it is natural to parametrize the support size by its \emph{excess} (or \emph{codimension}) $d=q-n-1$. For systems admitting a nondegenerate positive root, $d$ is precisely the dimension of the associated Gale dual system \cite{BihanSottileGale}. The smallest values of $d$ are completely understood. In the simplex case $d=0$, \eqref{eq:intro-system} reduces to an invertible linear system in the monomials and therefore has at most one nondegenerate positive root, so $N(n,n+1)=1$. In the circuit case $d=1$, Bihan \cite{BihanCircuit} used dessins d'enfants to establish the sharp bound $N(n,n+2)=n+1$, improving earlier fewnomial bounds \cite{BertrandBihanSottile} and complementing $\mathcal A$-discriminant studies of extremal configurations \cite{DickensteinEtAl}. Inspired by the search for a multivariate Descartes' rule of signs \cite{ItenbergRoy}, Bihan, Dickenstein, and Forsg{\aa}rd \cite{BihanDickensteinDescartes,BihanDickensteinForsgard} subsequently refined the circuit bound in terms of coefficient signs and affine dependencies, while sign conditions guaranteeing the existence of at least one positive root were investigated in \cite{BihanDickensteinGiaroli,wang2020systems}.

For arbitrary support excess $d\ge2$, a major breakthrough was the introduction of Gale duality into fewnomial root counting by Bihan and Sottile \cite{BihanSottile,BihanSottileGale} (see also \cite{BatesBihanSottile}). By transforming \eqref{eq:intro-system} into $d$ logarithmic equations on a $d$-dimensional polyhedral chamber and applying successive Khovanskii--Rolle reductions, they dramatically improved Khovanskii's original bound $2^{\binom{q}{2}}(n+1)^q$ to
\[
 N(n,n+d+1)\le\frac{e^2+3}{4}\,2^{\binom{d}{2}}n^d,
\]
which grows as $O(n^d)$ for fixed $d$ rather than exponentially in $n$. More recently, Bihan has developed sign-sensitive fewnomial bounds by tracking zeros forced in other chambers of the Gale arrangement \cite{BihanDesc26}, as well as formulas and bounds for the topological degree of sparse polynomial maps in terms of maximal minors of the exponent and coefficient matrices \cite{BihanDegreeDesc26,BihanDegree26}. These developments underscore the central role of boundary geometry and the zero loci of iterated Jacobians, both of which play a decisive part in the arguments of the present paper.

In this work, we advance all three fronts of the fewnomial root-counting problem: general lower bounds, general upper bounds, and the sharp resolution of the first open case beyond circuits.

\subsection*{Binomial-coefficient lower bounds}
Constructing fewnomial systems with many positive roots has traditionally relied on Viro's patchworking for complete intersections \cite{Sturmfels1994}, real toric geometry \cite{SoprunovaSottile}, tropical geometry \cite{ElHilany}, and positively decorated triangulations \cite{BSSPolyhedral}. For fixed $d\ge1$, the product construction of Bihan, Rojas, and Sottile \cite[Theorem~1]{BRS} yields $\lfloor(n+d)/d\rfloor^d$ nondegenerate positive roots for $n>d\ge1$, which behaves asymptotically as $n^d/d^d+O(n^{d-1})$ as $n\to\infty$. In the case $d=2$, Besevic \cite[Theorem~1.2]{Besevic26} recently constructed folded-Haas trinomial systems with at most three terms per equation and at most $n+3$ joint monomials, achieving a leading coefficient of $5/16$ in $n^2$. Meanwhile, the polyhedral method of Bihan, Santos, and Spaenlehauer \cite{BSSPolyhedral} produces strong lower bounds from triangulations and analyzes regimes where both $n$ and $d$ grow.

Our first main theorem provides a single, elementary, and explicit construction valid for all dimensions $n\ge1$ and all support excesses $d\ge1$, attaining an exact binomial-coefficient root count.

\begin{theorem}[Binomial-coefficient lower bound]\label{thm:B}
For all integers $n,d\ge1$, there is a system of $n$ ordinary polynomials in $n$ variables with integer coefficients, nonnegative integer exponents, exactly $n+d+1$ exponent vectors in its joint support, and exactly
\[
 \binom{n+d}{n}
\]
positive roots, all distinct and nondegenerate. Consequently,
\begin{equation}\label{eq:lower-main}
 N_{\Z}(n,n+d+1)\ge \binom{n+d}{n}.
\end{equation}
\end{theorem}

For any fixed $d\ge1$, the lower bound \eqref{eq:lower-main} has the asymptotic expansion $n^d/d!+O(n^{d-1})$ as $n\to\infty$. In particular, for every fixed $d\ge2$, it strictly improves the leading coefficient $1/d^d$ of the product construction \cite{BRS} by the factor $d^d/d!$, which grows exponentially in $d$. At $d=2$, the leading coefficient is $1/2$, improving upon the $5/16$ of \cite{Besevic26} and yielding six positive roots at $(n,d)=(2,2)$.

The proof of \Cref{thm:B} in \Cref{sec:lower} is entirely self-contained. Starting with a finite-difference system whose real exponents are given by logarithms at equally spaced nodes, we identify its positive solutions with the multiplicity vectors of univariate polynomials of degree at most $d$ supported at the reciprocal nodes. The same polynomial interpolation identity and Rolle's theorem establish nondegeneracy. Compactness of the solution set in logarithmic coordinates—deduced from a hyperplane support bound—ensures that the exact root count persists under rational approximation of the exponents, after which clearing denominators produces an integer polynomial system.

Independently, in a concurrent preprint \cite{BihanBinomial26} (December 2026), Bihan obtained the same $\binom{n+d}{n}$ lower bound for systems of $n$ equations in $n$ variables supported on $n+d+1$ common monomials. His construction relies on Viro's patchworking method---building a regular mixed subdivision with $\binom{n+d}{n}$ alternating fully mixed cells via linear index heights and univariate interpolation by induction on $n$, which yields a Vandermonde exponent matrix and an alternating-sign Vandermonde coefficient matrix---whereas our proof of \Cref{thm:B} is purely elementary and avoids patchworking, combining a forward-difference system with logarithmic exponents, Rolle's theorem, and rational approximation to produce an explicit integer polynomial system with exactly $\binom{n+d}{n}$ positive roots.

\subsection*{Unified upper bounds via determinantal resolution}
Turning to upper bounds, the Khovanskii--Rolle method bounds the number of positive roots recursively by passing from a logarithmic level set to the zeros of successive Jacobians, while accounting for the noncompact components of intermediate level curves. Bihan and Sottile \cite{BihanSottile} bounded these contributions using B\'ezout's theorem and polyhedral chamber geometry, obtaining the uniform leading constant $(e^2+3)/4\approx 2.5973$ on the scale $2^{\binom{d}{2}}n^d$. Lai, Du, Duan, and Fang \cite{LaiEtAl} subsequently sharpened the degree estimates for the Jacobian numerators.

A key geometric observation of the present paper is that the first cleared Jacobian is a determinant hypersurface $F_1(L)=\det M(L)$, whose higher-corank strata force common vanishing among the subsequent Jacobian numerators. Passing to the smooth projective incidence variety $Y$ that records left and right kernel lines of $M(L)$ resolves this hypersurface globally and renders every subsequent derivative cut intrinsic. Along the exceptional divisor $E$ over the corank-two locus, rank bounds for the projection differential and the Gale differential force initial vanishing orders $\alpha_1=3$ and $\alpha_2=1$. Dividing out these exceptional factors reduces the cut divisor classes; adjunction propagates the refined multiplicities to all higher stages, and a single Chern-class computation expresses every residual degree $A_k(n)$ as an explicit formal coefficient extraction. Combined with boundary face bounds derived from McMullen's upper bound theorem \cite{McMullen}, this yields our second main result.

\begin{theorem}\label{thm:C}
For all $n\ge2$ and $d\ge0$, systems with arbitrary real exponents satisfy
\begin{equation}\label{eq:C-main}
 N(n,n+d+1)\le B_d(n),
\end{equation}
where the bound $B_d(n)$ is defined explicitly in \Cref{subsec:bound-formula}. The cases $d=0$ and $d=1$ are sharp.
\end{theorem}

Comparing $B_d(n)$ against the benchmark scale $2^{\binom{d}{2}}n^d$ yields a remarkably clean uniform bound whose leading constant improves $(e^2+3)/4$ to $3/2$ and is in fact attained.

\begin{corollary}[A unified upper bound]\label{cor:simple-upper}
For every $n\ge2$ and $d\ge0$,
\begin{equation}\label{eq:C-product-three-halves}
 N(n,n+d+1)\le \tfrac32\,2^{\binom d2}n^d.
\end{equation}
The coefficient $3/2$ is attained at $(n,d)=(2,1)$.
\end{corollary}

\subsection*{The sharp bivariate five-monomial bound}
Beyond circuits ($d=1$), the first genuinely open frontier in fewnomial theory is the bivariate five-monomial case $(n,q)=(2,5)$, where $d=2$ and the Gale dual system is two-dimensional. Even for bivariate sparse systems, obtaining sharp bounds has proven notoriously delicate. Kouchnirenko conjectured that two bivariate trinomials have at most $4$ positive roots, until Haas \cite{Haas} constructed a counterexample with $5$ positive roots; Li, Rojas, and Wang \cite{LRW} then proved that $5$ is sharp for two trinomials and established the bound $2^m-2$ for a trinomial and an $m$-nomial, which was later improved to polynomial bounds in $m$ via Wronskians and dessins d'enfants \cite{KoiranPortierTavenas,ElHilanyKoiranTavenas}.

Note that two bivariate trinomials sharing a constant term form a special subcase of $(n,q)=(2,5)$. For general bivariate five-monomial systems, however, a substantial gap remained: El Hilany \cite[Theorem~1.1]{ElHilany} constructed a system with $7$ positive roots using nontransversal tropical intersections, whereas the best general upper bound for real exponents was $15$, due to Bihan and Sottile \cite[Theorem~3.10]{BihanSottile} (while \Cref{thm:C} gives $B_2(2)$ on the general scale). Our third main theorem closes this gap completely.

\begin{theorem}[Sharp five-monomial bound]\label{thm:A}
One has
\[
 N_{\Z}(2,5)=N_{\Q}(2,5)=N_{\R}(2,5)=8.
\]
Moreover, the lower bound is attained by an explicit pair of integer polynomials with five exponent vectors in their joint support.
\end{theorem}

The proof of \Cref{thm:A} combines an explicit construction with a refined geometric analysis of the planar Gale map. On the lower-bound side, we exhibit a symmetric integer system whose positive roots are counted exactly via a univariate elimination and Descartes' rule of signs. On the upper-bound side, two Rolle reductions—coupled with boundary residue parities, the topological degree, and the cusp count on the critical conic—show that a hypothetical ninth positive root can occur only in a rigidly constrained \emph{exceptional pentagon} with two chamber critical arcs and five cusps. Classifying the associated cubic tangent maps into real projective normal forms and analyzing the resulting scalar projections then excludes a ninth root in every case.

\subsection*{Organization of the paper}
In \Cref{sec:prelim}, we review positive Gale duality on the sum-one section and establish the persistence of finite sets of nondegenerate positive roots under small perturbations. \Cref{sec:lower} proves the binomial-coefficient lower bound (\Cref{thm:B}). \Cref{sec:C-rolle} develops the determinantal resolution of the first Jacobian hypersurface and proves the unified upper bounds (\Cref{thm:C} and \Cref{cor:simple-upper}). Finally, \Cref{sec:five-reduction} proves the sharp bivariate five-monomial bound (\Cref{thm:A}), beginning with the eight-root integer system and then carrying out the upper-bound reduction; technical verifications for the five-monomial upper bound are collected in Appendix~\ref{app}. 

\section{Positive Gale duality and persistence}\label{sec:prelim}

In this section, we set up the matrix formulation of fewnomial systems, recall positive Gale duality on a normalized affine section, and record the basic persistence lemma that allows us to perturb systems to generic rational data without losing selected nondegenerate roots.

Write a system \eqref{eq:intro-system} with $q=n+d+1$ joint monomials in matrix form as
\begin{equation}\label{eq:matrix-system}
 Cx^A=0,\qquad x^A=(x^{a_0},\ldots,x^{a_{q-1}})^\top,
\end{equation}
where $C\in\R^{n\times q}$ is the coefficient matrix and the columns of $A\in\R^{n\times q}$ are the exponent vectors $a_0,\ldots,a_{q-1}$. Augment $A$ by a row of ones and set
\[
 \widehat A=\begin{pmatrix}\one^\top\\ A\end{pmatrix}.
\]
The existence of a nondegenerate positive root forces the full-rank conditions
\begin{equation}\label{eq:fullrank}
 \rank C=n,\qquad \rank\widehat A=n+1.
\end{equation}
Indeed, at a nondegenerate positive root $x$, the logarithmic Jacobian $C\diag(x^A)A^\top$ has rank $n$. A nontrivial row relation in $C$ would immediately lower this rank, as would any nonzero $v\in\R^n$ satisfying $A^\top v\in\R\one$, since $Cx^A=0$ implies $C\diag(x^A)\one=0$.

Assume \eqref{eq:fullrank}. Let the columns of $B\in\R^{q\times d}$ form a basis of $\ker\widehat A$, and write $b_i\in\R^d$ for the $i$th row of $B$ ($0\le i\le q-1$). By definition of $\widehat A$, the rows are balanced and orthogonal to $A$:
\begin{equation}\label{eq:balanced}
 \sum_{i=0}^{q-1}b_i=0,\qquad AB=0.
\end{equation}
On the coefficient side, we fix the scale on each positive ray in $\ker C$ by working on the sum-one section
\begin{equation}\label{eq:positive-section}
 \Delta_C=\{L\in\ker C:L_i>0\text{ for every }i,\ \one^\top L=1\}.
\end{equation}
Whenever $\Delta_C$ is nonempty, it is an open subset of a $d$-dimensional affine space, on which the coordinate functions $L_i$ restrict to affine linear forms, and each positive ray in $\ker C$ meets $\Delta_C$ in a unique point.

\begin{proposition}[Positive Gale correspondence]\label{prop:gale}
Assume \eqref{eq:fullrank}. The positive solutions of \eqref{eq:matrix-system} are in bijection with the points of $\Delta_C$ satisfying
\begin{equation}\label{eq:gale-master}
 B^\top\log L=0.
\end{equation}
Moreover, this bijection preserves nondegeneracy. A nonzero target $c\in\R^d$ in the logarithmic equations $B^\top\log L=c$ corresponds to a positive diagonal rescaling of the columns of $C$, as described below.
\end{proposition}

\begin{proof}
This is positive Gale duality \cite[Theorem~2.2]{BihanSottile}. On the sum-one section $\Delta_C$, the forward map is $x\mapsto L=x^A/(\one^\top x^A)$. Conversely, given $L\in\Delta_C$ satisfying \eqref{eq:gale-master}, we have $\log L\in\ker B^\top=\operatorname{im}\widehat A^\top$; since $\widehat A$ has full row rank, there is a unique pair $(\lambda,z)\in\R\times\R^n$ with $\log L=\lambda\one+A^\top z$, giving the inverse map $L\mapsto e^z$.

To see that nondegeneracy is preserved, observe that a tangent vector $h\in T_L\Delta_C$ lies in the kernel of the differential of $L\mapsto B^\top\log L$ if and only if $B^\top\diag(L)^{-1}h=0$, i.e., $h=\diag(L)(\mu\one+A^\top v)$ for unique $(\mu,v)\in\R\times\R^n$. The tangency condition $\one^\top h=0$ uniquely determines $\mu$ in terms of $v$, while $Ch=0$ reduces to $C\diag(L)A^\top v=0$ because $CL=0$. Thus the kernels of the two differentials are isomorphic.
\end{proof}

More generally, to interpret a shifted Gale target $B^\top\log L=c$, choose $w\in\R^q$ with $B^\top w=c$ and set $D=\diag(e^{w_i})$. Then $B^\top\log(D^{-1}L)=0$, so $D^{-1}L$ is proportional to $x^A$ for a unique $x\in\R_{>0}^n$, which satisfies $(CD)x^A=0$. Choosing $w$ via a fixed linear right inverse of $B^\top$ ensures that the column rescaling $D$ approaches the identity as $c\to0$.

Combining this correspondence with the implicit-function theorem gives the persistence property used throughout the paper.

\begin{lemma}\label{lem:persistence}
Fix finitely many distinct nondegenerate positive roots of \eqref{eq:matrix-system}. Under all sufficiently small perturbations of the coefficients and exponents, each root continues uniquely within a sufficiently small prescribed neighborhood, remains positive and nondegenerate, and the continued roots remain pairwise distinct. The same conclusion holds for sufficiently small changes of the Gale target under the correspondence above.
\end{lemma}

\begin{proof}
In logarithmic coordinates $z=\log x$, the system \eqref{eq:matrix-system} depends analytically on $(z,A,C)$. Applying the implicit-function theorem in pairwise disjoint neighborhoods of the selected roots and intersecting the resulting finitely many parameter neighborhoods yields the unique continuation of each root. Since pairwise distinctness of the exponent vectors and nonvanishing of the coefficient columns are open conditions, the exact joint support is also preserved. The statement for small Gale-target shifts follows immediately from the continuous column rescaling above.
\end{proof}

\section{A binomial-coefficient lower bound}\label{sec:lower}

In this section we prove \Cref{thm:B}. The construction proceeds in four steps: we first introduce a finite-difference system with real logarithmic exponents and classify all of its positive solutions via univariate polynomial interpolation and Rolle's theorem; second, we establish nondegeneracy of every root by differentiating the same interpolation identity; third, we prove that the exact root count persists under small perturbations of the exponents by showing that nearby solutions remain in a common compact set in logarithmic coordinates; and finally, we approximate the exponents by nonnegative rationals and clear denominators to obtain an integer polynomial system.

\begin{proof}[Proof of \Cref{thm:B}]
Fix integers $n,d\ge1$, set $M=n+d$, and define the equally spaced nodes
\[
 t_k=\frac{k}{2nM},\qquad 0\le k\le M.
\]
For each $0\le k\le M$, define the real exponent vector $a_k\in\R^n$ by
\[
 (a_k)_i=-\log(1-it_k),\qquad 1\le i\le n.
\]
Since $0\le it_k\le 1/2$ for all $i,k$, every entry $(a_k)_i$ is nonnegative, and the vectors $a_0,\ldots,a_M$ are pairwise distinct because the first coordinate $(a_k)_1=-\log(1-t_k)$ increases strictly with $k$. Consider the system of $n$ equations in $n$ variables given by the higher-order forward differences
\begin{equation}\label{eq:lower-original}
 \sum_{k=0}^{r}(-1)^{r-k}\binom rk x^{a_k}=0,
 \qquad r=d+1,\ldots,d+n.
\end{equation}

\emph{Step 1: Classification of positive roots.}
Let $C_0\in\R^{n\times(M+1)}$ be the coefficient matrix of \eqref{eq:lower-original}. Its last $n$ columns form a lower-triangular matrix with ones on the diagonal, so $\rank C_0=n$ and $\dim\ker C_0=d+1$. Because forward differences of order greater than $d$ annihilate every polynomial of degree at most $d$ evaluated at the equally spaced nodes $t_0,\ldots,t_M$, and evaluation at $M+1>d$ distinct nodes is injective on polynomials of degree at most $d$, comparing dimensions yields
\begin{equation}\label{eq:kerC0}
 \ker C_0=\{(Q(t_0),\ldots,Q(t_M))^\top:
                    Q\in\R[t],\ \deg Q\le d\}.
\end{equation}

Now let $x\in\R_{>0}^n$ be an arbitrary positive solution of \eqref{eq:lower-original}, and write $m_i=-\log x_i$ for $1\le i\le n$. Then $x^{a_k}=P_m(t_k)$ for $0\le k\le M$, where
\[
 P_m(t)=\prod_{i=1}^n(1-it)^{m_i}.
\]
By \eqref{eq:kerC0}, there exists a unique polynomial $Q\in\R[t]$ of degree at most $d$ such that $Q(t_k)=P_m(t_k)$, and hence $Q(t_k)/P_m(t_k)=1$, for all $0\le k\le M$. Put
\[
 R(t)=\prod_{i=1}^n(1-it),\qquad
 S_m(t)=\sum_{i=1}^n m_i\frac{R(t)}{t-1/i}.
\]
Since $P_m'(t)/P_m(t)=S_m(t)/R(t)$, differentiating $Q/P_m$ yields
\begin{equation}\label{eq:interpolant-derivative}
 (Q/P_m)'=\frac{N_{m,Q}}{R P_m},\qquad
 N_{m,Q}=RQ'-S_m Q,\qquad \deg N_{m,Q}\le M-1.
\end{equation}
Throughout the node interval $[t_0,t_M]=[0,1/(2n)]$, both $R(t)$ and $P_m(t)$ are strictly positive. Since $Q/P_m$ takes the value $1$ at all $M+1$ nodes, Rolle's theorem provides at least $M$ distinct zeros of $N_{m,Q}$ in $(t_0,t_M)$. Because $\deg N_{m,Q}\le M-1$, it follows that $N_{m,Q}\equiv0$, and hence $Q'/Q=S_m/R$ as rational functions. Comparing residues at $t=1/i$ shows that each $m_i$ must be the multiplicity of $1/i$ as a root of $Q$ (possibly zero). In particular, $m=(m_1,\ldots,m_n)\in\Z_{\ge0}^n$ with $\sum_{i=1}^n m_i\le d$.

Conversely, every vector $m\in\Z_{\ge0}^n$ with $\sum_{i=1}^n m_i\le d$ defines a polynomial $P_m(t)$ of degree at most $d$, so \eqref{eq:kerC0} guarantees that $x(m)=(e^{-m_1},\ldots,e^{-m_n})$ is a positive solution of \eqref{eq:lower-original}. These are therefore all positive solutions, and their exact number is $\binom{n+d}{n}$.

\emph{Step 2: Nondegeneracy.}
Fix a solution $x(m)$ as above, and let $v\in\R^n$ lie in the kernel of the Jacobian of \eqref{eq:lower-original} with respect to the coordinates $m$. Differentiating the sample vector $(P_{m+sv}(t_k))_{k=0}^M$ at $s=0$ produces a vector in $\ker C_0$, which by \eqref{eq:kerC0} equals $(V(t_k))_{k=0}^M$ for some polynomial $V\in\R[t]$ of degree at most $d$. Varying $(m,Q)$ along $(m+sv,Q+sV)$ in \eqref{eq:interpolant-derivative} and denoting $\left.\frac{\partial}{\partial s}\right|_{s=0}$ by a dot, we see that $\dot{(Q/P_m)}$ vanishes at all $M+1$ nodes. Since $N_{m,Q}\equiv0$, differentiating \eqref{eq:interpolant-derivative} with respect to $s$ at $s=0$ gives
\[
 \bigl(\dot{(Q/P_m)}\bigr)'=\frac{\dot N_{m,Q}}{R P_m},
\]
where $\deg \dot N_{m,Q}\le M-1$. Applying Rolle's theorem again yields $\dot N_{m,Q}\equiv0$. Using $Q'/Q=S_m/R$ to simplify $\dot N_{m,Q}=RV'-S_v Q-S_m V=0$, we obtain
\[
 (V/Q)'=\frac{S_v}{R}=\sum_{i=1}^n\frac{v_i}{t-1/i}.
\]
Because the derivative of a rational function has zero residue at every finite pole, we conclude that $v_i=0$ for all $1\le i\le n$. Thus $v=0$, proving that every positive root of \eqref{eq:lower-original} is nondegenerate.

\emph{Step 3: Persistence of the exact root count.}
We next show that the exact count $\binom{n+d}{n}$ persists under sufficiently small perturbations of the exponents $a_k$. Observe first that every nonzero vector in $\ker C_0$ has at least $n+1$ nonzero entries, since by \eqref{eq:kerC0} a nonzero polynomial $Q$ of degree at most $d$ vanishes at most $d$ times among the $M+1=n+d+1$ nodes. On the other hand, every affine hyperplane in $\R^n$ contains at most $n$ of the exponent vectors $a_0,\ldots,a_M$. Indeed, if a nontrivial affine combination $\alpha_0+\sum_{i=1}^n\alpha_i\log(1-it)$ vanished at $n+1$ nodes, then by Rolle's theorem its derivative $-\sum_{i=1}^n i\alpha_i/(1-it)$ would have at least $n$ zeros in $(t_0,t_M)$; since its numerator over $R(t)$ has degree at most $n-1$, the derivative would vanish identically. Comparing residues at $t=1/i$ would then force $\alpha_1=\cdots=\alpha_n=0$, and evaluating at a node would force $\alpha_0=0$ as well.

We claim that all positive solutions of sufficiently nearby systems lie in a common compact subset of logarithmic coordinates $z=\log x$. Suppose to the contrary that there exist perturbed exponents $a_k'\to a_k$ and solutions $x'$ with $z=\log x'$ satisfying $\|z\|\to\infty$. Passing to a subsequence, we may assume $z/\|z\|\to u$ for some unit vector $u\in\R^n$, and that the normalized vector
\[
 \frac{(e^{a_0'\cdot z},\ldots,e^{a_M'\cdot z})^\top}{\sum_{k=0}^M e^{a_k'\cdot z}}
\]
converges in the closed simplex to a limit $L\in\ker C_0$ with $\one^\top L=1$. For every $k$ not maximizing $a_k\cdot u$, the ratio $e^{(a_k'-a_\ell')\cdot z}$ tends to zero relative to any maximizer $\ell$, so the support of $L$ is contained in the set of maximizers of $a_k\cdot u$. Because these maximizers lie on a single affine hyperplane, $|\supp L|\le n$, contradicting the lower bound $|\supp L|\ge n+1$ for nonzero vectors in $\ker C_0$.

Hence all positive roots of systems with exponents sufficiently close to $(a_0,\ldots,a_M)$ remain in a common compact set in logarithmic coordinates. By \Cref{lem:persistence}, each of the $\binom{n+d}{n}$ nondegenerate roots of \eqref{eq:lower-original} continues uniquely inside a small prescribed neighborhood. Any additional positive root of a sequence of converging perturbations would admit a subsequence converging to a positive root of \eqref{eq:lower-original} outside those neighborhoods, contradicting Step~1. Thus every sufficiently close exponent perturbation has exactly $\binom{n+d}{n}$ positive roots, all distinct and nondegenerate.

\emph{Step 4: Passage to integer polynomials.}
Choose nonnegative rational vectors $A_0,\ldots,A_M\in\Q_{\ge0}^n$ sufficiently close to $a_0,\ldots,a_M$ so that the perturbed system retains the exact count of $\binom{n+d}{n}$ nondegenerate positive roots and pairwise distinct exponents. Let $D\in\Z_{\ge1}$ be a common denominator of all coordinates of $A_0,\ldots,A_M$. Substituting $x_i=X_i^D$ yields the integer polynomial system
\begin{equation}\label{eq:integer-lower-system}
 \sum_{k=0}^{r}(-1)^{r-k}\binom rk X^{D A_k}=0,
 \qquad r=d+1,\ldots,d+n.
\end{equation}
Because the power map $X\mapsto(X_1^D,\ldots,X_n^D)$ is a diffeomorphism of $\R_{>0}^n$, the system \eqref{eq:integer-lower-system} has exactly $\binom{n+d}{n}$ distinct nondegenerate positive roots. Its exponents $DA_0,\ldots,DA_M\in\Z_{\ge0}^n$ are pairwise distinct, every monomial appears with nonzero coefficient in the last equation ($r=d+n$), and all coefficients are integers. This completes the proof of \Cref{thm:B}.
\end{proof}

\section{A unified upper bound}\label{sec:C-rolle}

This section establishes the upper bound $B_d(n)$ of \Cref{thm:C} and derives the uniform estimate of \Cref{cor:simple-upper}. In \Cref{subsec:bound-formula}, we record the explicit formula for $B_d(n)$ and dispose of the base cases $d=0$ and $d=1$. The remainder of the section treats $d\ge2$: we first organize the Khovanskii--Rolle reductions and bound the boundary contributions via polyhedral face counts; next, we resolve the first determinantal Jacobian hypersurface by its kernel-line incidence variety and determine the intrinsic cut divisor classes; we then construct compatible transverse cuts preserving all Rolle witnesses; and finally, we evaluate the resulting residual degrees by a Chern-class computation and prove the uniform constant $3/2$.

\subsection{The bound and the simplex and circuit cases}\label{subsec:bound-formula}

We begin by defining the sequences that enter the bound $B_d(n)$ in \Cref{thm:C}. For integers $n\ge2$ and $i\ge1$, write
\begin{equation}\label{eq:deltaI}
 \delta_i(n)=2^{i-1}(n-1)+1,\qquad
 I_k(n)=\prod_{i=1}^k\delta_i(n),\qquad I_0(n)=1,
\end{equation}
and define the exceptional multiplicity weights
\begin{equation}\label{eq:unified-mu}
 \mu_i=\begin{cases}2,&1\le i\le3,\\
              3\cdot2^{i-4},&i\ge4.\end{cases}
\end{equation}
Set $A_0(n)=1$, and for each $k\ge1$ define the residual degree
\begin{equation}\label{eq:unified-degree}
 A_k(n)=[u^{n-1}v^{n-1}]
 \frac{(1+u)^n(1+v)^n}{1+u+v}\cdot\prod_{i=2}^k
    \left(\delta_i(n)-\mu_i(n-1)+\mu_i(u+v)\right),
\end{equation}
where brackets denote formal coefficient extraction in the power-series expansion at $u=v=0$ and an empty product equals $1$. Let $E^K(n,d,p)$ be the face factor defined in \eqref{eq:unified-face} below, and let $m_n=\lfloor(n+2)/2\rfloor$ be the terminal factor from \eqref{eq:C-7-12}. We set $B_0(n)=1$, $B_1(n)=n+1$, and for $d\ge2$,
\begin{equation}\label{eq:unified-bound}
 B_d(n)=A_d(n)
 +\left\lfloor\frac{m_n A_{d-1}(n)}2\right\rfloor
 +\sum_{p=2}^d\left\lfloor
 \frac{E^K(n,d,p) A_{d-p}(n)}2\right\rfloor.
\end{equation}

The base cases $d=0$ and $d=1$ follow directly from positive Gale duality. For $d=0$, the full-rank Gale correspondence (\Cref{prop:gale}) yields a zero-dimensional section $\Delta_C$ and hence at most one nondegenerate positive root, attained by $x_i-1=0$ ($i=1,\ldots,n$). For $d=1$, the sharp circuit bound $B_1(n)=n+1$ holds for arbitrary real exponents by the following elementary argument.

\begin{lemma}\label{lem:C-circuit}
Every real-exponent system with $n+2$ joint monomials has at most $n+1$ nondegenerate positive roots.
\end{lemma}

\begin{proof}
Suppose the system admits a nondegenerate positive root; then the full-rank conditions \eqref{eq:fullrank} hold and \Cref{prop:gale} applies. The positive Gale section $\Delta_C$ is an open interval on an affine line, and the Gale map takes the form $g=\sum_{i=0}^{n+1}w_i\log L_i$ with $\sum_{i=0}^{n+1}w_i=0$. Differentiating $g$ and clearing the $n+2$ affine denominators produces a rational function whose numerator has degree at most $n+1$; however, the coefficient of degree $n+1$ cancels by the balance relation $\sum_i w_i=0$ (this remains true even if some $L_i$ are constant). Hence the numerator of $g'$ has degree at most $n$. Unless $g$ is constant—in which case it has no regular level points—Rolle's theorem implies that $g$ takes any regular value at most $n+1$ times on $\Delta_C$.
\end{proof}

Since \Cref{thm:B} attains $\binom{n+1}{n}=n+1$ for $d=1$, both cases $d=0$ and $d=1$ of \Cref{thm:C} are sharp.

\subsection{Rolle steps and boundary contributions}

We now assume $n\ge2$ and $d\ge2$, with $q=n+d+1$. Following \cite{BihanSottile}, we bound the number of positive roots by replacing one logarithmic equation at a time with a derivative cut. This subsection sets up the intrinsic derivative sections, establishes the deleted-pole Rolle inequality at each stage, and bounds the resulting boundary contributions.

\subsubsection{Derivative sections and pole deletion}
It suffices to bound the cardinality of an arbitrary finite set $R_0$ of nondegenerate positive roots. By \Cref{lem:persistence}, we may perturb the system slightly to rational coefficient and exponent matrices $C,A$ such that both $C$ and $\widehat A$ are full spark (every maximal minor is nonzero) while retaining one nondegenerate root in each of the pairwise disjoint neighborhoods of the points of $R_0$. Positive Gale duality (\Cref{prop:gale}, see also \cite{BihanSottileGale}) identifies these continued roots with regular points on a single logarithmic level on $\PP(\ker C)\simeq\PP^d$:
\begin{equation}\label{eq:C-7-1}
 \phi_j=\sum_i w_{ji}\log L_i=c_j,\qquad\sum_i w_{ji}=0.
\end{equation}

At stage $k=d-p$ (where $p=d-k$ is the residual dimension), $n+p+1$ coordinate labels remain active. Fix an order in which labels are deleted, and choose rational bases of the nested weight spaces $\ker\widehat A_I$ for the active subsets $I$. Because $\widehat A$ is full spark, deleting one active label lowers the dimension of $\ker\widehat A_I$ from $p$ to $p-1$. Consequently, the full and reduced Gale targets are surjective linear projections of the initial Gale target $c$. On sign strata away from the coordinate hyperplanes we write $\log|L_i|$; by balance ($\sum_i w_{ji}=0$), each logarithmic differential $d\phi_j=\sum_i w_{ji}\,dL_i/L_i$ descends to a well-defined meromorphic $1$-form on projective space.

On any smooth projective residual $p$-fold $Y_k$ carrying the pullbacks of the coordinate forms $L_i$, define
\begin{equation}\label{eq:intrinsic-section}
 \omega_k=\left(\prod_{i\text{ active}}L_i\right)
        \bigwedge_{j=1}^{p}\left(\sum_i w_{ji}\frac{dL_i}{L_i}\right).
\end{equation}
This expression defines a global regular section of $K_{Y_k}+(n+p+1)h$, where $h$ denotes the pullback of the hyperplane class from $\PP^d$: in the expansion of the wedge product, repeated differentials $dL_i\wedge dL_i$ vanish, so every nonzero term has pairwise distinct denominators that are canceled by $\prod_{i\text{ active}}L_i$, and balance guarantees independence of the choice of projective frame. In particular, \eqref{eq:intrinsic-section} remains valid at simultaneous zeros of several coordinate forms. Note that the factors $\delta_i(n)$ in \eqref{eq:deltaI} are precisely the ordinary Jacobian degrees obtained without accounting for exceptional vanishing \cite[Lemmas~3.3 and~3.5(2)]{LaiEtAl}.

Our counting argument works on smooth regular levels; \Cref{lem:C-history} below will construct a common Gale target and transverse cuts that preserve all Rolle witnesses selected here. At stage $k=d-p$ with $p\ge2$, row operations on the $p$ active logarithmic equations eliminate a chosen active coordinate form $a$ from the first $p-1$ equations. Temporarily relaxing the inequality $a>0$ yields a smooth real stage curve $\mathcal C$ (cut out by the first $p-1$ logarithmic equations on the locus where all other active forms are positive), on which the remaining logarithm takes the form
\begin{equation}\label{eq:C-7-3}
 g=\gamma\log|a|+r,\qquad\gamma\ne0,
\end{equation}
away from the simple zeros of $a$, with $r$ smooth across each simple zero of $a$.

\begin{lemma}\label{lem:C-deleted-pole}
At a stage $k=d-p$ with $p\ge2$, let $\mathcal C$ be the smooth real stage curve on which all active labels other than $a$ are positive and the simple zeros of $a$ are included. Let $b_k$ denote the number of noncompact connected components of $\mathcal C$. On a regular level of $g$, write $r_k$ for the number of selected distinct level points with $a>0$. Then there exist $w_k$ pairwise disjoint compact intervals in $\mathcal C\setminus\{a=0\}$, each having opposite signs of the derivative of $g$ at its endpoints in a continuous local parameter, such that
\begin{equation}\label{eq:C-7-4}
 r_k\le w_k+b_k.
\end{equation}
\end{lemma}

\begin{proof}
Consider the connected components of $\mathcal C$, omitting any component that contains no selected point. Each remaining component is diffeomorphic either to a circle or to a line, partitioned by the simple zeros of $a$ into open intervals on which $a$ has constant sign.

In any open interval where $a>0$ containing $m>0$ selected points, consider the $m-1$ open gaps between consecutive points. On each gap, $g$ takes equal values at the two endpoints and is nonconstant because the level is regular. By the mean value theorem, the derivative of $g$ assumes both signs in the gap; by real analyticity, there is an isolated sign change around which we choose a compact subinterval with opposite endpoint derivative signs. Similarly, on any bounded open interval where $a<0$ between two consecutive zeros of $a$, the expression \eqref{eq:C-7-3} shows that $g$ tends to the same infinite limit at both endpoints, which again yields a compact subinterval with opposite endpoint derivative signs. (Any derivative zero retained in such a negative interval still counts at the next stage because all remaining active coordinates are positive there and the subsequent logarithms omit $a$.)

Now sum these counts over each component:
\begin{itemize}
\item On a circle with poles, the positive and negative intervals alternate in equal numbers, so every positive interval is paired with a bounded negative interval, giving at least as many chosen subintervals as selected points.
\item On a pole-free positive circle, we also use the cyclic gap between the last and first selected points, again obtaining as many subintervals as selected points.
\item On a line with poles, the number of positive intervals exceeds the number of bounded negative intervals by at most one; on a pole-free line, at most one selected point remains unpaired.
\end{itemize}
Thus each noncompact component leaves at most one selected point unaccounted for. Because all chosen compact subintervals lie in disjoint gaps, summing over all components proves \eqref{eq:C-7-4}.
\end{proof}

Observe that on each selected stage curve, the regular level sets are finite: after exponentiating the rational logarithmic equations, they become discrete semialgebraic sets. Consequently, only finitely many endpoint signs need to be preserved when perturbing cuts in \Cref{lem:C-history}.

\subsubsection{Boundary faces and the terminal curve}
In the deleted-pole inequality \eqref{eq:C-7-4}, the intervals counted by $w_k$ produce witnesses for the next cut. To bound the remaining term $b_k$, we trace the ends of the stage curve $\mathcal C$ to the boundary of the chamber. After deleting the current pole $a$, precisely $q-(k+1)=n+p$ coordinate forms remain active. Near a regular codimension-$p$ face of the rational Gale chamber where $p$ of these active forms vanish, the first $p-1$ logarithmic equations take the local form
\begin{equation}\label{eq:C-7-5}
 R\log t+h(t)=c,\qquad
 R\in\Q^{(p-1)\times p},\quad\rank R=p-1.
\end{equation}
Here, in a local projective frame on the transverse residual $p$-fold, the $p$ vanishing forms serve as local coordinates $t_1,\ldots,t_p$, while the remaining active forms stay nonzero and their logarithms form the smooth function $h(t)$.

\begin{lemma}\label{lem:ends-common}
Suppose the smooth residual $p$-fold meets every coordinate stratum transversely and contains no point on more than $p$ coordinate hyperplanes. Then every end of an expanded reduced level approaches a $p$-fold face of the retained coordinates, and each such face point supports at most one entering positive half-branch.
\end{lemma}

\begin{proof}
We first verify that any $p-1$ columns of the reduced weight matrix $W$ (with $p-1$ rows and $n+p$ columns) are linearly independent. Indeed, any vector supported on those $p-1$ columns and orthogonal to the rows of $W$ lies in the row space of the augmented exponent matrix restricted to the $n+p$ retained labels. Since it vanishes on the complementary $n+1$ columns, full spark of $\widehat A$ forces it to be zero.

The reduced level is relatively closed and smooth away from the boundary of the retained positive coordinates. Consider any boundary accumulation point at which $s$ retained coordinates vanish, with $1\le s<p$. By the preceding paragraph, the corresponding $s$ columns of $W$ are linearly independent; applying a left inverse of those columns to the local logarithmic equation bounds all $s$ divergent logarithms, a contradiction. Because more than $p$ simultaneously vanishing coordinates are excluded by hypothesis, every boundary accumulation point must lie on a $p$-fold face. By transversality and compactness, there are only finitely many such face points. Since the accumulation set of an end in the compact projective residual variety is the intersection of nested compact connected tail closures, it is nonempty and connected, and therefore consists of a single face point.

At that face point, let $B$ be a right inverse of $R$ in \eqref{eq:C-7-5}. The local change of coordinates
\[
 y_i=t_i\exp\bigl([B(h(t)-c)]_i\bigr)
\]
preserves the positive orthant and is a local diffeomorphism at the origin, because its Jacobian there is diagonal with positive entries. In the $y$-coordinates, \eqref{eq:C-7-5} becomes $R\log y=0$. Letting $m$ span the one-dimensional kernel $\ker R$, the positive solutions are $y_i=s^{m_i}$ ($s>0$). These define a single positive half-branch approaching the origin if $m$ can be chosen strictly positive, and none otherwise. The same argument applies verbatim when $p=1$.
\end{proof}

To bound the number of admissible $p$-fold faces for $2\le p\le d$, we introduce the combinatorial quantities
\begin{align}
 \nu(2b,p)&=\binom{b+p}{p}+\binom{b+p-1}{p},
 &\nu(2b+1,p)&=2\binom{b+p}{p},\label{eq:C-7-7}\\
 f(v,d,p)&=\sum_{i=0}^{p}
 \binom{d-i}{d-p}
 \binom{v-d-1+\min(i,d-i)}{\min(i,d-i)},\label{eq:C-7-8}\\
 f^a(v,d,p)&=\begin{cases}f(v,d,p),&v\ge d+1,\\
                                  \binom vp,&v\le d,
                         \end{cases}\notag\\
 E^a(n,d,p)&=\min\left\{\binom{n+p}{p},\nu(n,p),
                                      f^a(n+p,d,p)\right\},\label{eq:C-7-9}
\end{align}
together with the refinement
\begin{equation}\label{eq:unified-face}
 E^K(n,d,p)=\begin{cases}
  \min\{E^a(n,3,2),2n\},&d=3,\ p=2,\\
  E^a(n,d,p),&\text{otherwise}.
 \end{cases}
\end{equation}
The three terms in $E^a(n,d,p)$ bound, respectively, all $p$-element coordinate subsets, the vertices of the positive-kernel polytope, and the codimension-$p$ faces of the active chamber.

Let us verify each of these bounds. First, a face can support an entering half-branch only if its $p$ columns of $W$ admit a strictly positive kernel vector, which gives a minimal positive support and hence a vertex of the polytope $\{z\ge0:Wz=0,\ \sum_i z_i=1\}$. Indeed, the columns of such a support span $\R^{p-1}$ and contain $0$ in the interior of their convex hull, so adding sufficiently small positive weights on the remaining columns produces a strictly positive feasible point. This polytope has dimension $n$ and at most $n+p$ facets; applying McMullen's upper bound theorem \cite{McMullen} to its polar dual yields the vertex bound $\nu(n,p)$. Second, if $n+p\ge d+1$, the $n+p$ active forms span the dual coordinate space, so their sum-one chamber is a bounded simple $d$-polytope (by full spark), and McMullen's upper bound theorem bounds its number of codimension-$p$ faces by $f(n+p,d,p)$; when $n+p\le d$, we simply bound by all $\binom{n+p}{p}$ subsets. Finally, in the special case $d=3$ and $p=2$, admissible pairs correspond to adjacent facets of the $3$-dimensional chamber whose residues have opposite signs. Such pairs form a simple bipartite subgraph of the planar dual facet graph on at most $n+2$ vertices, which has at most $2n$ edges (this holds directly when there are at most two vertices as well).

Now let $\Delta_k$ be an upper bound on the number of ordinary intersection points of a general complementary linear slice with the residual cycle after $k$ cuts, with $\Delta_0=1$, and at $k=d$ let $\Delta_d$ bound the total number of isolated points of the final zero-dimensional cut. For $p=d-k\ge2$, each admissible $p$-fold face contributes at most $\Delta_k$ ends by \Cref{lem:ends-common}. Since each noncompact component of $\mathcal C$ has two ends, pairing the ends yields
\begin{equation}\label{eq:C-7-10}
 b_k\le\left\lfloor\frac{\Delta_k E^K(n,d,p)}2\right\rfloor.
\end{equation}

At the terminal stage $k=d-1$ (where $p=1$), we work on the entire real locus $\widetilde Y(\R)$ of the smooth projective terminal curve, with $g=\sum_i w_i\log|L_i|$ defined away from the poles. Let $r_{d-1}$ be the number of selected regular level points in the common-sign chamber, and let $h_+$ and $h_-$ count the active coordinate forms with positive and negative weights $w_i$, respectively, so that $h_++h_-=n+2$. Each active hyperplane cuts the terminal curve transversely in at most $\Delta_{d-1}$ points. On each real circle component of $\widetilde Y(\R)$, consecutive selected points in the same chamber interval enclose a derivative sign change, and every interval between consecutive poles of the same sign likewise forces a derivative sign change; only transitions between poles of opposite signs can absorb a chamber interval without producing an extra sign change. Pairing opposite-sign poles therefore yields $w_{d-1}$ disjoint pole-free intervals with opposite derivative signs at their endpoints satisfying
\begin{equation}\label{eq:C-7-11}
 r_{d-1}\le w_{d-1}+
 \left\lfloor\frac{\Delta_{d-1}\min(h_+,h_-)}{2}\right\rfloor
 \le w_{d-1}+\left\lfloor\frac{m_n\Delta_{d-1}}2\right\rfloor,
\end{equation}
where
\begin{equation}\label{eq:C-7-12}
 m_n=\left\lfloor\frac{n+2}{2}\right\rfloor.
\end{equation}

\subsection{The determinantal resolution and the cut classes}

To improve upon the B\'ezout degree products $I_k(n)$, we exploit the determinantal structure of the first cleared Jacobian. In this subsection we establish rank-stratum transversality for the Jacobian matrix, resolve the determinant hypersurface via its left and right kernel-line incidence variety $Y$, and compute the intrinsic cut divisor classes $D_i$ after dividing out the exceptional vanishing along $E$.

\subsubsection{The first Jacobian and rank transversality}
For a coefficient matrix $C$ and exponent matrix $A$, consider the degree-one matrix section
\[
 M(L)=C\diag(L)A^{\top},\qquad [L]\in\PP(\ker C),
\]
and write $S_r=\{[L]\in\PP(\ker C):\corank M(L)\ge r\}$ for its corank strata.

\begin{lemma}\label{lem:C-generic-rank-strata}
Fix a real coefficient matrix $C$ for which every $n$ columns are linearly independent. In every nonempty open set of exponent matrices one can choose a rational matrix $A$ such that $M(L)=C\diag(L)A^{\top}$ is transverse, in local trivializations, to every exact matrix-rank stratum on every nonempty coordinate stratum of $\PP(\ker C)$ after complexification. In particular, the exact-corank-$r$ loci are smooth of codimension $r^2$ wherever nonempty, and $\dim S_3\le d-9$. Moreover, such a matrix $A$ may be chosen within any finite-root persistence neighborhood.
\end{lemma}

\begin{proof}
Because $C$ is full spark, every nonzero $L\in\ker C$ has at least $n+1$ nonzero coordinates. Hence $C\diag(L)$ is surjective, so varying $A$ at fixed $[L]$ realizes all variations of $M(L)$. On each complex coordinate stratum, the universal inverse image of every exact-rank stratum is therefore smooth. Applying generic smoothness to its projection onto exponent space and intersecting the resulting finitely many Zariski open sets over all strata and charts yields a nonempty Zariski open set defined over $\R$ on which $M$ is transverse to all strata. This open set contains rational points in every real persistence neighborhood, and the dimension statements follow from the fact that the exact-corank-$r$ matrix stratum has codimension $r^2$.
\end{proof}

We now identify the first cleared Jacobian with $\det M(L)$. Let $W$ be a matrix whose rows form a basis of $\ker\widehat A$, and work in an affine gauge $u^{\top}L=1$ on $\ker C$. Up to a fixed nonzero scalar, the determinant of the logarithmic differential $d\phi$ restricted to the tangent space of this affine slice equals the determinant of the square block matrix with row blocks $W\diag(1/L)$, $u^{\top}$, and $C$. Multiplying column $i$ by $L_i$ clears the denominators. Now, for any complementary block of rows $B$, $\det[W;B]$ is a fixed nonzero scalar multiple of $\det(B\widehat A^{\top})$, since both are volume forms on the quotient by the row space of $W$. For the lower two blocks after column multiplication, we obtain
\[
 B\widehat A^{\top}=
 \begin{pmatrix}1&u^{\top}\diag(L)A^{\top}\\
                 0&M(L)\end{pmatrix}.
\]
Hence the first cleared Jacobian numerator is a nonzero constant multiple of $\det M(L)$. On the coordinate torus, this same block identity determines the corank: the stacked matrix restricts the logarithmic rows to the tangent slice, column scaling by $L_i$ is invertible, and $\ker W=\operatorname{im}\widehat A^{\top}$ identifies $\ker[W;B]$ with $\ker(B\widehat A^{\top})$, yielding $\corank d\phi=\corank M$ for the full Gale map $\phi$.

Fixing rational full-spark data $(C,A)$ in the persistence neighborhood of the selected roots (with $\widehat A$ also full spark and satisfying \Cref{lem:C-generic-rank-strata}), the first intrinsic derivative section $\omega_0$ on $\PP(\ker C)\simeq\PP^d$ has degree $n$ and is a nonzero constant multiple of
\begin{equation}\label{eq:C-8-1}
 F_1(L)=\det M(L),\qquad M(L)=C\diag(L)A^{\top}.
\end{equation}

\subsubsection{The kernel-line incidence variety and its canonical class}
Recording a left and a right kernel line of $M(L)$ resolves the determinant hypersurface $\{F_1=0\}$ globally, including all higher-corank strata, and provides a smooth projective variety on which every subsequent logarithmic differential yields an intrinsic section of an explicit line bundle. Define the incidence variety
\begin{equation}\label{eq:incidence}
 Y=\{([L],[u_0],[v_0])\in
 \PP^d\times\PP^{n-1}\times\PP^{n-1}:
 M(L)v_0=0,\ M(L)^{\top}u_0=0\}.
\end{equation}
Let $\pi:Y\to\PP^d$ be the first projection, and let $h,u,v$ denote the pullbacks of the hyperplane classes from the three factors of $X=\PP^d\times\PP^{n-1}\times\PP^{n-1}$ (using the same symbols for their restrictions to $Y$).

\begin{proposition}\label{prop:incidence}
Under the transversality of \Cref{lem:C-generic-rank-strata}, $Y$ is smooth of dimension $d-1$, and its intersection with the inverse image of every coordinate stratum is smooth of the expected dimension or empty. Above the exact-corank-$r$ locus on a stratum with $s$ zero coordinates, the inverse image in $Y$ has dimension at most
\begin{equation}\label{eq:incidence-strata}
 d-1-s-(r-1)^2.
\end{equation}
Moreover, the adjugate defines an effective Cartier divisor $E$ on $Y$, supported on $\pi^{-1}(S_2)$, with class
\begin{equation}\label{eq:C-8-3}
 e=[E]=(n-1)h-u-v,
\end{equation}
and its multiplicity along each prime divisor in its support is $1$.
\end{proposition}

\begin{proof}
Write $V_0$ and $U_0$ for the source and target vector spaces of $M$, and set $V=\langle v_0\rangle\subset V_0$ and $U=\langle u_0\rangle\subset U_0^*$. For fixed lines $U$ and $V$, the matrices satisfying $Mv_0=0$ and $M^{\top}u_0=0$ form the vector subbundle
\[
 \operatorname{Hom}(V_0/V,U^\perp)\otimes\mathcal O(h)
 \ \subset\ \operatorname{Hom}(V_0,U_0)\otimes\mathcal O(h)
\]
of codimension $n^2-(n-1)^2=2n-1$. Whenever $M$ has corank $r$, the induced square map $\bar M:V_0/V\to U^\perp\otimes\mathcal O(h)$ has corank $r-1$, and its exact-rank stratum is smooth of codimension $(r-1)^2$ inside the subbundle.

Over the exact-corank-$r$ matrix stratum, the two kernel lines vary in the projectivizations of the left and right kernel bundles, so the projection from this incidence stratum to the matrix stratum is smooth and its differential covers all tangents to the matrix stratum in a local trivialization. By \Cref{lem:C-generic-rank-strata}, varying $L$ along any coordinate stratum supplies the complementary matrix directions, while the two projective line coordinates vary freely. Hence $(L,U,V)\mapsto(M(L),U,V)$ is transverse both to the incidence subbundle and to each of its exact-rank strata. Subtracting the codimensions $(2n-1)$ and $(r-1)^2$ from $d-s+2(n-1)$ yields \eqref{eq:incidence-strata} (with equality whenever nonempty), and the subbundle codimension alone gives smoothness of $Y$ and of its coordinate sections.

In local bases adapted to $U$ and $V$, the adjugate scalar equals $s_E=\det\bar M$ up to a unit. Because $\det(U^\perp)$ and $\det(V_0/V)$ have classes $-u$ and $v$, respectively, the section $s_E$ takes values in the line bundle of class $(n-1)h-u-v$. Its zero locus is $\pi^{-1}(S_2)$, which has positive codimension in $Y$ by \eqref{eq:incidence-strata}, so $s_E$ defines an effective Cartier divisor $E$ of class \eqref{eq:C-8-3}. Over the exact-corank-$2$ locus, $\bar M$ has corank $1$ and $\det\bar M$ cuts out a smooth hypersurface in the subbundle, so transversality makes the pullback divisor reduced there. Finally, strata of corank $r\ge3$ have codimension at least $(r-1)^2\ge4$ in $Y$, so they contribute no divisorial components.
\end{proof}

Note that $\pi:Y\to S_1$ is an isomorphism over $S_1\setminus S_2$, and if $S_2$ is empty then $s_E$ is nowhere vanishing and $e=0$.

To compute the canonical class of $Y$, observe that on $X=\PP^d\times\PP^{n-1}\times\PP^{n-1}$, the quotient by the incidence subbundle records the pair $(Mv_0,M^{\top}u_0)$ modulo the scalar relation $u_0^{\top}Mv_0=v_0^{\top}M^{\top}u_0$. It is therefore the rank-$(2n-1)$ vector bundle $\mathcal E$ fitting into the exact sequence
\begin{equation}\label{eq:incidence-bundle}
\begin{split}
0\longrightarrow\mathcal E\longrightarrow&
 \mathcal O_X(h+v)^{\oplus n}\oplus
 \mathcal O_X(h+u)^{\oplus n}\\
 &\longrightarrow\mathcal O_X(h+u+v)\longrightarrow0,
\end{split}
\end{equation}
where the last map pairs each vector with the opposite kernel line and takes the difference; this map is everywhere surjective. The identity $u_0^{\top}Mv_0=v_0^{\top}M^{\top}u_0$ yields a global section of $\mathcal E$ whose zero locus is $Y$, and this section is regular by \Cref{prop:incidence}. Adjunction therefore gives
\begin{align}
 K_Y&=-(d+1)h-n(u+v)+(2n-1)h+(n-1)(u+v)\notag\\
    &=(2n-d-2)h-u-v=(n-d-1)h+e.\label{eq:incidence-canonical}
\end{align}

\subsubsection{Exceptional vanishing and the cut classes}
Starting from $Y_1=Y$, we will construct a sequence of smooth projective varieties $Y_k\subset Y$ of dimension $d-k$ using the intrinsic derivative sections \eqref{eq:intrinsic-section}. The next lemma quantifies the forced vanishing of $\omega_k$ along the exceptional divisor $E$, which supplies the first two corrections to the ordinary adjunction degrees.

\begin{lemma}\label{lem:exceptional-orders}
For $1\le k\le d-1$, let $Y_k\subset Y$ be a smooth residual cut transverse to the coordinate and rank strata. Then
\[
 \omega_k/s_E^{\alpha_k}\in
 H^0\bigl(Y_k,K_{Y_k}+(n+d-k+1)h-\alpha_k e\bigr),
 \qquad
 \alpha_k=\begin{cases}3,&k=1,\\1,&k=2,\\0,&k\ge3,\end{cases}
\]
where $s_E$ denotes the restriction of the exceptional section to $Y_k$.
\end{lemma}

\begin{proof}
If $E\cap Y_k$ is empty there is nothing to divide out, and for $k\ge3$ the regularity of \eqref{eq:intrinsic-section} already gives the claim. Assume therefore that $k\in\{1,2\}$ and let $D$ be any prime divisorial component of $E\cap Y_k$. By \eqref{eq:incidence-strata} and transversality of $Y_k$, the generic point of $D$ lies over the exact-corank-$2$ locus in the coordinate torus, where $s_E$ is a local uniformizer by \Cref{prop:incidence} and transversality.

By the Jacobian calculation above, $\corank d\phi=\corank M=2$ at the generic point of $D$, so the $p=d-k$ retained logarithmic rows have rank at most $d-2$ along $D$. Moreover, the fiber of $\pi$ over the exact-corank-$2$ locus is $\PP^1\times\PP^1$ of dimension $2$, so the differential $d\pi$ on $Y$ has rank at most $(d-1)-2=d-3$ along $D$, and the same rank bound holds for its restriction $d\pi|_{TY_k}$.

Over the local discrete valuation ring at $D$, any matrix whose reduction modulo $s_E$ has rank at most $b$ has every $p\times p$ minor divisible by $s_E^{(p-b)_+}$, where $x_+=\max(x,0)$ (splitting off the unit pivots leaves a complementary block divisible by $s_E$). Up to a unit, $\omega_k$ is the top wedge product of the retained Gale differential composed with $d\pi|_{TY_k}$. Applying the Cauchy--Binet formula to this composition gives
\[
 \ord_D(\omega_k)\ge\bigl(p-(d-2)\bigr)_++\bigl(p-(d-3)\bigr)_+.
\]
For $k=1$ ($p=d-1$) this lower bound equals $1+2=3$; for $k=2$ ($p=d-2$) it equals $0+1=1$. Since $Y_k$ is smooth, verifying these vanishing orders along all prime divisors $D$ of $E\cap Y_k$ establishes that $\omega_k/s_E^{\alpha_k}$ is a regular global section.
\end{proof}

We now define the cut divisor classes on $Y$ for $i\ge2$ by
\begin{equation}\label{eq:incidence-divisors}
 D_i=\delta_i h-\mu_i e
    =\bigl(\delta_i-\mu_i(n-1)\bigr)h+\mu_i(u+v).
\end{equation}
Suppose inductively that the preceding cuts $Y_2,\ldots,Y_k$ have classes $D_2,\ldots,D_k$ and meet the coordinate and rank strata transversely. By \eqref{eq:incidence-canonical}, \Cref{lem:exceptional-orders}, and successive adjunction, the corrected derivative section $s^0_{k+1}=\omega_k/s_E^{\alpha_k}$ lies in the line bundle of class
\begin{align*}
 K_{Y_k}+(n+d-k+1)h-\alpha_k e
 &=K_Y+\sum_{i=2}^k D_i+(n+d-k+1)h-\alpha_k e\\
 &=\delta_{k+1}h-
       \left(\sum_{i=2}^k\mu_i-1+\alpha_k\right)e,
\end{align*}
which equals $D_{k+1}|_{Y_k}$ provided $\mu_i$ satisfies the recurrence
\begin{equation}\label{eq:intrinsic-recurrence}
 \mu_{k+1}=\sum_{i=2}^k\mu_i-1+\alpha_k\qquad(k\ge1).
\end{equation}
Solving \eqref{eq:intrinsic-recurrence} with $\alpha_1=3$, $\alpha_2=1$, and $\alpha_k=0$ ($k\ge3$) gives $\mu_2=2$, $\mu_3=2$, $\mu_4=3$, and $\mu_{i+1}=2\mu_i$ for $i\ge4$, recovering \eqref{eq:unified-mu} exactly. Furthermore, the coefficient of $h$ in \eqref{eq:incidence-divisors} is $1$ for $i=2$, $2(n-1)+1$ for $i=3$, and $5\cdot2^{i-4}(n-1)+1$ for $i\ge4$, while $\mu_i>0$. Every $D_i$ is therefore the restriction of a globally generated ample line bundle on $X$, whose global sections we use in the next subsection to perturb $s^0_i$ into transverse cuts.

\subsection{Compatible cuts and the root count}

Having determined the intrinsic cut classes $D_i$, we now show that all stages of the Rolle recursion can be realized simultaneously on a single common regular Gale target by small transverse perturbations of the corrected sections $s^0_i$.

\begin{lemma}\label{lem:C-history}
Every finite family $R_0$ of nondegenerate positive roots can be continued to a single common regular Gale target. At this target, there exist successive smooth projective cuts $Y_k\subset Y$ ($1\le k\le d$) of classes $D_2,\ldots,D_k$ that retain a distinct regular point in every selected sign-changing Rolle interval and meet all coordinate and exact-rank strata transversely.
\end{lemma}

\begin{proof}
Choose the initial Gale target within the persistence neighborhood of $R_0$. Because the full and reduced targets are surjective linear projections of the initial target, Sard's theorem allows us to choose a common target that is simultaneously regular on the finitely many real domains and on all coordinate and rank strata of $\PP^d$ and $Y$. At stages $k=0,1,2$ with $p=d-k\ge2$, the reduced levels miss $S_2$ downstairs because their codimension $p-1=d-k-1$ exceeds $\dim S_2$ (indeed, $\codim S_2=4$, so $\dim S_2=d-4<p-1$ for $k\le2$, and on any $s$-fold coordinate stratum $\dim(S_2\cap\text{stratum})\le d-4-s<p-1$ as well). At a terminal stage ($p=1$) with $k\in\{1,2\}$, we have $d\le3$, so $S_2$ is empty. On the fixed first cut $Y_1=Y$, each selected interval from stage $0$ contains a zero of $F_1$, and since the reduced level misses $S_2$, these zeros lift uniquely to regular points of the full level on $Y$.

Proceed inductively for $k\ge1$. At stage $k$, select the finitely many disjoint pole-free compact intervals with opposite endpoint derivative signs supplied by \Cref{lem:C-deleted-pole} (for $k\le d-2$) or by \eqref{eq:C-7-11} on the entire terminal curve (for $k=d-1$). Along a reduced level, the independence of the retained differentials implies that \eqref{eq:intrinsic-section} equals the derivative of the last logarithm times a nowhere-vanishing factor in a local frame. Whenever $\alpha_k>0$ (i.e., $k\in\{1,2\}$), the intervals avoid $E$ by the preceding paragraph, so dividing $\omega_k$ by $s_E^{\alpha_k}$ preserves the opposite signs at the endpoints of each interval. For $k\ge3$, $\alpha_k=0$ and no division occurs, even on $E$. Consequently, any sufficiently small perturbation of $s^0_{k+1}$ within $H^0(Y_k,D_{k+1}|_{Y_k})$ retains at least one zero in each of the finitely many disjoint intervals.

Since $D_{k+1}$ is globally generated over $\R$ on $X$, the evaluation map on global sections is surjective at every point. By Bertini's theorem on the complexified algebraic strata, the locus of sections whose zero set is smooth and transverse to all coordinate and exact-rank strata is a nonempty Zariski open subset of $H^0(X,D_{k+1})$; its intersection with the real vector space $H^0_{\R}(X,D_{k+1})$ is therefore a dense Euclidean open set. Intersecting this open set with the full-measure set given by Sard's theorem on the fixed real level fibers yields an arbitrarily small real perturbation of $s^0_{k+1}$ whose zero locus $Y_{k+1}$ is smooth and transverse to all coordinate strata, all exact-rank strata, and all future full and reduced level fibers. In particular, every retained zero is regular at the next stage, and any intersection of negative expected dimension is empty.

Finally, intersecting the smooth rank and coordinate strata of \eqref{eq:incidence-strata} with $k-1$ transverse cuts shows that the locus in $Y_k$ of exact corank $r$ lying over an $s$-fold coordinate stratum has dimension at most
\begin{equation}\label{eq:cut-strata}
 d-k-s-(r-1)^2.
\end{equation}
Combined with fixed-level regularity, this guarantees transversality of the current pole on the reduced level, so all inductive hypotheses persist through $k=d$.
\end{proof}

We now connect the dimension bound \eqref{eq:cut-strata} to the residual degrees and the Rolle recursion. For $k=d-p$, \eqref{eq:cut-strata} excludes points on $Y_k$ with more than $p$ vanishing coordinates, and at $s=p$ it forces $r=1$ (excluding corank $\ge2$). Thus the $p$ retained face coordinates are transverse on $Y_k$ and the projection $\pi$ is a local isomorphism there (for $k=0$, the same regularity follows directly from full spark). Consequently, \Cref{lem:ends-common} applies at every stage.

Define the residual degrees on $Y$ by
\begin{equation}\label{eq:residual-incidence}
 \Delta_0=1,\qquad
 \Delta_k=\int_Y h^{d-k}\prod_{i=2}^k D_i
       \qquad(1\le k\le d).
\end{equation}
Since each cut $Y_k$ is a regular zero divisor in $Y_{k-1}$, its fundamental cycle is obtained by intersecting the previous cycle with $D_k$. By the projection formula, $\Delta_k$ is the degree of the intersection of $p=d-k$ coordinate hyperplanes with $Y_k$, so each transverse $p$-fold face meets $Y_k$ in at most $\Delta_k$ points. At the terminal stage, the smooth projective curve $Y_{d-1}$ meets each active hyperplane transversely in at most $\Delta_{d-1}$ points and avoids all pairwise intersections; its real locus is a union of circles, so \eqref{eq:C-7-11} applies directly. Finally, the zero-dimensional projective cut $Y_d$ contains at most $\Delta_d$ points.

Writing $r_k$ for the number of selected regular points at stage $k$ (with $r_0=|R_0|$), combining \Cref{lem:C-deleted-pole}, \eqref{eq:C-7-10}, \eqref{eq:C-7-11}, and \Cref{lem:C-history} yields the recursion
\begin{equation}\label{eq:C-witness-recursion}
\begin{aligned}
 r_k&\le r_{k+1}+b_k &&(0\le k\le d-2),\\
 r_{d-1}&\le r_d+
       \left\lfloor\frac{m_n\Delta_{d-1}}{2}\right\rfloor,
 \qquad r_d\le\Delta_d.
\end{aligned}
\end{equation}

\subsection{Residual degrees and upper bounds}\label{subsec:C-10-2}

It remains to evaluate the intersection numbers $\Delta_k$ in \eqref{eq:residual-incidence} and deduce the uniform estimate of \Cref{cor:simple-upper}.

From the exact sequence \eqref{eq:incidence-bundle}, the total Chern polynomial of the rank-$(2n-1)$ bundle $\mathcal E$ on $X=\PP^d\times\PP^{n-1}\times\PP^{n-1}$ is
\[
 c_t(\mathcal E)=
 \frac{(1+(h+u)t)^n(1+(h+v)t)^n}{1+(h+u+v)t}.
\]
Its top Chern class is therefore
\begin{equation}\label{eq:top-incidence}
 c_{2n-1}(\mathcal E)
 =\frac{(h+u)^n(h+v)^n-u^n v^n}{h+u+v}.
\end{equation}
Indeed, substituting $t=-1/(h+u+v)$ shows that the degree-$2n$ term in the formal expansion of $c_t(\mathcal E)$ vanishes after subtracting $u^n v^n$, because $((h+u)-(h+u+v))^n((h+v)-(h+u+v))^n=u^n v^n$; multiplying the truncated polynomial by $1+(h+u+v)t$ verifies \eqref{eq:top-incidence} and confirms that the numerator is divisible by $h+u+v$.

Because $Y$ is the zero locus of a regular section of $\mathcal E$, its fundamental class in the Chow ring of $X$ is $[Y]=c_{2n-1}(\mathcal E)\cap[X]$ (see \cite{Fulton}). Since $u^n=v^n=0$ in $A^*(X)$, substituting \eqref{eq:incidence-divisors} into \eqref{eq:residual-incidence} gives
\[
 \Delta_k=[h^k u^{n-1}v^{n-1}]\,
 c_{2n-1}(\mathcal E)
 \prod_{i=2}^k
 \bigl((\delta_i-\mu_i(n-1))h+\mu_i(u+v)\bigr).
\]
By homogeneity we may set $h=1$ in this coefficient extraction, and the term $u^n v^n$ contributes zero after formal division by $1+u+v$. Comparing with \eqref{eq:unified-degree} yields the exact equality
\begin{equation}\label{eq:unified-degree-equality}
 \Delta_k=A_k(n)\qquad(0\le k\le d).
\end{equation}
In particular, $A_1(n)=n$: expanding $((1+u)(1+v))^n=(1+u+v+uv)^n$ in powers of $uv$ and dividing by $1+u+v$, only the $(uv)^{n-1}$ term can contribute to $[u^{n-1}v^{n-1}]$, since any term with $(uv)^\ell$ ($\ell<n-1$) has remaining degree at most $n-\ell-1<2(n-\ell-1)$, while $(uv)^n$ exceeds the target degree in both variables.

For $d\ge2$, summing the recursion \eqref{eq:C-witness-recursion} and substituting \eqref{eq:C-7-10} and \eqref{eq:unified-degree-equality} gives $|R_0|\le B_d(n)$ with $B_d(n)$ as in \eqref{eq:unified-bound}. Taking the supremum over all finite subsets $R_0$ of nondegenerate positive roots proves \eqref{eq:C-main} and completes the proof of \Cref{thm:C}.

To deduce the uniform bound of \Cref{cor:simple-upper}, set $P_d(n)=2^{\binom d2}n^d$.

\begin{lemma}\label{lm:uniform-arithmetic}
For all integers $n\ge2$ and $d\ge0$,
\[
 B_d(n)\le \tfrac32\,P_d(n).
\]
\end{lemma}

\begin{proof}
For $d=0$ and $d=1$, the inequality holds directly since $B_0(n)=1\le 3/2$ and $B_1(n)=n+1\le \tfrac32 n$ for $n\ge2$.

Assume now that $d\ge2$. We first show that $A_k(n)\le I_k(n)$ for all $0\le k\le d$. This is immediate for $k=0$, where both sides equal $1$. For $1\le k\le d$, note from \eqref{eq:C-8-3} and \eqref{eq:incidence-divisors} that $\delta_i h-D_i=\mu_i[E]$ is an effective divisor class, while both $D_i$ and $h$ are globally generated on $Y$. Replacing each factor $D_i$ successively by $\delta_i h$ in \eqref{eq:residual-incidence} cannot decrease the intersection number, because intersecting an effective divisor with globally generated classes yields a nonnegative degree. Since $\int_Y h^{d-1}=A_1(n)=n=\delta_1(n)$, \eqref{eq:unified-degree-equality} gives $A_k(n)\le I_k(n)$.

Dropping the floor functions in \eqref{eq:unified-bound} and using $m_n\le n+1$ together with $E^K(n,d,p)\le\binom{n+p}{p}$, we obtain $B_d(n)\le U_d(n)$, where
\[
 U_d(n)=I_d(n)+\frac12\sum_{p=1}^d b_p I_{d-p}(n),
 \qquad b_p=\binom{n+p}{p}.
\]
Fix $n\ge2$ and compare $U_{d+1}/I_{d+1}$ with $U_d/I_d$. For each $1\le p<d$, increasing $d$ by $1$ multiplies the $p$th summand of $U_d/I_d$ by $\delta_{d+1-p}/\delta_{d+1}<1$. Moreover, the last two summands of $U_{d+1}/I_{d+1}$ together are strictly smaller than the last summand of $U_d/I_d$, because
\[
 \frac{b_d I_1(n)+b_{d+1}}{b_d}
    =n+1+\frac{n}{d+1}<\delta_{d+1}(n).
\]
Indeed, $\delta_{d+1}(n)-(n+1)=(2^d-1)(n-1)-1\ge 3(n-1)-1>n/(d+1)$ for all $n,d\ge2$. Hence $U_d(n)/I_d(n)$ is decreasing in $d\ge2$. The ratio $I_d(n)/P_d(n)$ is also decreasing in $d$, since increasing $d$ by $1$ multiplies it by $\delta_{d+1}(n)/(2^d n)<1$. Consequently,
\[
 \frac{B_d(n)}{P_d(n)}\le\frac{U_d(n)}{P_d(n)}\le\frac{U_2(n)}{P_2(n)}
 =\frac{11n^2+n+2}{8n^2}\le\frac32,
\]
where the final inequality follows from $12n^2-(11n^2+n+2)=(n-2)(n+1)\ge0$ for $n\ge2$.
\end{proof}

Combining \Cref{thm:C} with \Cref{lm:uniform-arithmetic} proves \Cref{cor:simple-upper}. Equality at $(n,d)=(2,1)$ holds because $N(2,4)=3=\tfrac32\cdot 2^0\cdot 2^1$ by the sharp circuit bound.

\begin{remark}[Quantitative comparison of upper bounds]\label{rem:bound-comparison}
Because $\codim S_2=4$ in $\PP^d$, the exceptional divisor $E$ is empty for $d\le3$, so $A_d(n)=I_d(n)$ in those dimensions and the improvement of $B_d(n)$ over previous bounds comes from the sharper boundary-face and terminal estimates. Starting at $d=4$, the determinantal resolution yields a strict reduction $A_d(n)<I_d(n)$ that grows rapidly with $d$. \Cref{tab:bound-comparison} compares the lower bound $\binom{n+d}{n}$ of \Cref{thm:B}, the bound $B_d(n)$ of \Cref{thm:C}, the ordinary-degree analogue $B_d^{\mathrm{ord}}(n)$ obtained by replacing $A_k(n)$ with $I_k(n)$ in \eqref{eq:unified-bound}, the uniform bound $\lfloor\tfrac32\,P_d(n)\rfloor$ of \Cref{cor:simple-upper}, and the Bihan--Sottile bound $\lfloor\frac{e^2+3}{4}\,P_d(n)\rfloor$ \cite{BihanSottile}.
\end{remark}

\begin{table}[!htbp]
\centering
\caption{Comparison of lower and upper bounds on $N(n,n+d+1)$ for small $(n,d)$, illustrating the strict reduction $B_d(n)<B_d^{\mathrm{ord}}(n)$ from the determinantal resolution for $d\ge4$.}
\label{tab:bound-comparison}
\begin{tabular}{@{}ccccccr@{}}
\toprule
$(n,d)$ & $\binom{n+d}{n}$ & $B_d(n)$ & $B_d^{\mathrm{ord}}(n)$ & $\lfloor\tfrac32 P_d(n)\rfloor$ & Bihan--Sottile & $A_d(n)/I_d(n)$ \\
\midrule
$(2,2)$ & $6$  & $10$    & $10$    & $12$     & $20$     & $1.0000$ \\
$(3,2)$ & $10$ & $20$    & $20$    & $27$     & $46$     & $1.0000$ \\
$(4,2)$ & $15$ & $37$    & $37$    & $48$     & $83$     & $1.0000$ \\
$(2,3)$ & $10$ & $42$    & $42$    & $96$     & $166$    & $1.0000$ \\
$(3,3)$ & $20$ & $163$   & $163$   & $324$    & $561$    & $1.0000$ \\
$(4,3)$ & $35$ & $427$   & $427$   & $768$    & $1329$   & $1.0000$ \\
$(2,4)$ & $15$ & $296$   & $320$   & $1536$   & $2659$   & $0.9111$ \\
$(3,4)$ & $35$ & $2348$  & $2492$  & $7776$   & $13464$  & $0.9373$ \\
$(4,4)$ & $70$ & $9330$  & $9810$  & $24576$  & $42553$  & $0.9473$ \\
$(2,5)$ & $21$ & $3936$  & $4944$  & $49152$  & $85107$  & $0.7856$ \\
$(3,5)$ & $56$ & $66564$ & $78516$ & $373248$ & $646282$ & $0.8441$ \\
\bottomrule
\end{tabular}
\end{table}

\section{The sharp bivariate five-monomial bound}\label{sec:five-reduction}

This section proves \Cref{thm:A}, establishing that $N_{\Z}(2,5)=N_{\Q}(2,5)=N_{\R}(2,5)=8$. In \Cref{sec:attainment}, we construct an explicit integer polynomial system with five joint monomials and verify that it has exactly eight distinct nondegenerate positive roots. For the matching upper bound $N_{\R}(2,5)\le8$, we pass in \Cref{subsec:five-gale} to the planar Gale map and parametrize its critical conic; we then apply two Rolle reductions and parity/degree constraints to show that any hypothetical ninth root can occur only in a rigidly constrained \emph{exceptional pentagon} (\Cref{prop:screening}). Next, \Cref{subsec:cubic-model} classifies the cubic tangent maps of this exceptional pentagon into real projective normal forms (\Cref{prop:cubic-model}), and the final subsection uses scalar projections and phase-change estimates to rule out a ninth root in every remaining case.

\subsection{An integer system attaining eight roots}\label{sec:attainment}

We begin with the lower bound. Consider the integer polynomial system $S(x,y)=T_0(x,y)=0$, where
\begin{align}
 S(x,y)&=3385x^{16}y^3-4729x^5(y+y^{16})+1171(1+y^{22}),\label{eq:example-S}\\
 T_0(x,y)&=x^5(y-y^{16})-1+y^{22}.\label{eq:example-T}
\end{align}
Its joint monomial support consists of exactly five exponent vectors:
\begin{equation}\label{eq:example-support}
 \{(16,3),(5,1),(5,16),(0,0),(0,22)\}.
\end{equation}
We count its positive roots directly by separating the line $y=1$ from the complement $y\ne1$, where $T_0=0$ expresses $x$ as a univariate function of $y$, and applying Descartes' rule of signs.

On the line $y=1$, the equation $T_0(x,1)=0$ holds identically, while $S(x,1)=0$ reduces to the trinomial
\begin{equation}\label{eq:line-poly}
 P_1(x):=S(x,1)=3385x^{16}-9458x^5+2342=0.
\end{equation}
Evaluating $P_1$ at $3/4$, $4/5$, and $11/10$ yields the signs $+,-,+$, respectively. By Descartes' rule of signs, $P_1$ has at most two positive roots counted with multiplicity; hence each of the intervals $(3/4,4/5)$ and $(4/5,11/10)$ contains a unique simple root.

Off the line $y=1$, write $G_r(y)=1+y+\cdots+y^{r-1}$ for $r\ge1$, and define the polynomials
\begin{equation}\label{eq:eliminant-data}
 A(y)=G_{22}(y),\qquad B(y)=G_{15}(y),\qquad
 M(y)=3558G_{37}(y)+5900y^{15}G_7(y),
\end{equation}
all of which are strictly positive for $y>0$. Since $T_0(x,y)=(y-y^{16})(x^5-\rho(y))$ with $\rho(y)=A(y)/(yB(y))$, the positive solutions with $y\ne1$ are precisely the points $(g(y),y)$ where $y\in(0,\infty)\setminus\{1\}$ is a zero of $F(y)=S(g(y),y)$ and $g(y)=\rho(y)^{1/5}$. Both $g$ and $F$ are real analytic on $(0,\infty)$. Using the identity $M(y)=4729A(y)(1+y^{15})-1171B(y)(1+y^{22})$, substituting $x=g(y)$ into \eqref{eq:example-S} gives
\[
 F(y)=\frac{3385A(y)^3}{B(y)^3}g(y)-\frac{M(y)}{B(y)}.
\]
Since both terms are strictly positive on $(0,\infty)$, the sign of $F(y)$ at a positive rational $y=a/b$ ($a,b\in\Z_{\ge1}$) agrees with the sign of the difference of their fifth powers; clearing denominators yields the integer expression
\[
 3385^5 g_{22}^{16}
 -ab\,g_{15}^{11}(3558 g_{37}+5900a^{15}b^{15}g_7)^5,
 \qquad g_r=\sum_{j=0}^{r-1}a^j b^{r-1-j}.
\]
Direct evaluation gives the exact sign table
\[
 \begin{array}{c|ccccc}
 y&9/10&19/20&49/50&199/200&1\\\hline
 F(y)&+&-&+&-&-
 \end{array}
\]
Consequently, $F$ has at least three distinct sign-changing zeros in $(0,1)$. Because $y^{r-1}G_r(1/y)=G_r(y)$, we have the reciprocity identities
\[
 g(1/y)=\frac{g(y)}{y},\qquad F(1/y)=y^{-22}F(y),
\]
so the reciprocals of these three zeros furnish at least three further sign-changing zeros in $(1,\infty)$.

To show that there are no other off-line zeros and that all six are simple, consider the ratio of the fifth powers of the two positive terms in $F(y)$:
\[
 R(y)=\frac{3385^5 A(y)^{16}}{y B(y)^{11}M(y)^5}
     =\frac{3385^5 U^{16}}{y V^{11}W^5},\qquad
 \begin{cases}
 U=y^{22}-1,\quad V=y^{15}-1,\\
 W=3558(y^{37}-1)+5900(y^{22}-y^{15}),
 \end{cases}
\]
where $U=(y-1)A$, $V=(y-1)B$, and $W=(y-1)M$. By the first expression, $R$ is strictly positive and real analytic on all of $(0,\infty)$, including $y=1$. Because $t^5-1$ has a simple zero at $t=1$, the level $R(y)=1$ has the exact same zeros and multiplicities on $(0,\infty)$ as $F(y)=0$. Moreover, reciprocity of $A,B,M$ gives $R(1/y)=R(y)$, which forces $R'(1)=0$.

Setting $\mathcal D=y\,d/dy$, form the logarithmic-derivative numerator
\[
 Q=UVW\,\mathcal D\log R
   =16(\mathcal D U)VW-UVW-11U(\mathcal D V)W-5UV(\mathcal D W).
\]
Each term on the right-hand side has its monomial support contained in
\[
 \{0,22\}+\{0,15\}+\{0,15,22,37\}
 =\{0,15,22,30,37,44,52,59,74\},
\]
a set of nine exponents. Since $R(y)$ grows linearly as $y\to\infty$, the polynomial $Q$ is not identically zero, so Descartes' rule of signs implies that $Q$ has at most eight positive roots counted with multiplicity. At $y=1$, the simple zeros of $U,V,W$ together with $R'(1)=0$ give $Q$ a zero of multiplicity at least $4$. Hence $R'$ has at most four positive zeros away from $y=1$, counted with multiplicity. On each of the intervals $(0,1)$ and $(1,\infty)$, Rolle's theorem implies that $k$ zeros of $R-1$ (counted with multiplicity) force at least $k-1$ zeros of $R'$ (counted with multiplicity). Thus $R-1$—and hence $F$—has at most $4+2=6$ zeros on $(0,\infty)\setminus\{1\}$ counted with multiplicity. Since the sign table already provides six distinct off-line zeros, there are no others and all six are simple.

Finally, we verify nondegeneracy of all eight roots. Let $J=\det D(S,T_0)$ denote the Jacobian determinant of $(S,T_0)$. Along $y=1$, direct differentiation yields
\begin{equation}\label{eq:line-jacobian}
 J(x,1)=P_1'(x)(22-15x^5).
\end{equation}
At the two roots on $y=1$, we have $P_1'(x)\ne0$ by simplicity, while $22-15x^5=0$ occurs only at $x=(22/15)^{1/5}=g(1)$, where $S(g(1),1)=F(1)\ne0$. Hence both on-line roots are nondegenerate. Off the line $y=1$, differentiating $T_0(g(y),y)=0$ gives $g'(y)=-(T_0)_y/(T_0)_x$, and therefore
\[
 J(g(y),y)=-(T_0)_x(g(y),y)F'(y).
\]
Since $(T_0)_x(g(y),y)=5g(y)^4(y-y^{16})\ne0$ for $y\ne1$, simplicity of each zero of $F$ implies nondegeneracy of the corresponding system root.

Thus the integer system \eqref{eq:example-S}--\eqref{eq:example-T} has exactly eight positive roots, all distinct and nondegenerate, establishing $N_{\Z}(2,5)\ge8$.

\subsection{The Gale map and its critical conic}\label{subsec:five-gale}

We now turn to the upper bound $N_{\R}(2,5)\le8$. Suppose for contradiction that a real-exponent five-monomial system in two variables has at least nine nondegenerate positive roots, and select nine of them. By \Cref{prop:gale}, the full-rank system yields nine regular points in a single fiber of the planar Gale map. Choosing affine coordinates $(u,v)$ on the sum-one section $\Delta_C\subset\ker C$, the five coordinate forms $L_0,\ldots,L_4$ satisfy $\sum_{i=0}^4 L_i=1$, while the Gale rows $b_0,\ldots,b_4\in\R^2$ satisfy $\sum_{i=0}^4 b_i=0$. The Gale chamber and map are therefore
\begin{equation}\label{eq:five-gale}
 \Delta=\{(u,v):L_i(u,v)>0\ \forall i\},\qquad
 \Psi(u,v)=\sum_{i=0}^{4}b_i\log L_i(u,v),\qquad \sum_{i=0}^{4} b_i=0.
\end{equation}
Because its closure embeds into the standard $4$-simplex, the open convex polygon $\Delta$ is bounded and has three, four, or five sides. Any form $L_i$ whose zero line carries no side of $\Delta$ is called \emph{redundant}.

By \Cref{prop:legal-generic}, we may perturb the system slightly to admissible generic data at a regular target $c\in\R^2$ while retaining the nine selected nondegenerate fiber points. In particular, pairwise Gale rows are linearly independent, every triple of form rows is independent, the critical conic is smooth and transverse to the five form lines, the critical image has only ordinary cusps (whose parameters avoid ramification), and the associated cubic tangent map has simple ramification.

We first record properness of $\Psi$. Along an open edge of $\Delta$, only a single term $b_i\log L_i$ is unbounded; at a vertex where $L_i=L_j=0$, the singular part is $b_i\log L_i+b_j\log L_j$ while the remaining terms stay bounded. Since $b_i$ and $b_j$ are linearly independent, $\|\Psi(u,v)\|\to\infty$ as $(u,v)\to\partial\Delta$. Compactness of $\overline\Delta$ therefore implies that $\Psi:\Delta\to\R^2$ is proper. Consequently, every regular fiber $\Psi^{-1}(c)$ is compact and discrete, hence finite, and its cardinality $\nu=\#\Psi^{-1}(c)$ satisfies the parity relation
\begin{equation}\label{eq:fiber-parity}
 \nu\equiv\deg\Psi\pmod2.
\end{equation}

Inside $\Delta$, the critical locus of $\Psi$ is cut out by the cleared Jacobian
\begin{equation}\label{eq:critical-Q}
 Q=\left(\prod_{i=0}^{4}L_i\right)\det D\Psi.
\end{equation}
In the Cauchy--Binet expansion of $\det D\Psi$, each term has two distinct denominators, leaving a product of three affine factors after clearing denominators. To determine the cubic part of $Q$, replace each affine form $L_i$ by its linear part $\ell_i$. Away from the lines $\{\ell_i=0\}$, Euler's identity gives that the radial derivative of $\sum_i b_i\log|\ell_i|$ equals $\sum_i b_i=0$, so its Jacobian determinant vanishes identically. The cubic part of $Q$ therefore vanishes, giving
\begin{equation}\label{eq:conic-degree}
 \deg Q\le2.
\end{equation}
Under our genericity assumptions, the projective closure $\mathcal C=\{Q=0\}\subset\PP^2$ is a smooth real conic.

To parametrize $\mathcal C$ uniformly across all chamber shapes, observe that the five dual points corresponding to the form rows $L_i$ lie on a unique smooth real conic in $(\PP^2)^*$ (no three are collinear). After a real projective change of coordinates on the space of binary quadratics, we can write
\begin{equation}\label{eq:quadratic-lift}
 L_i(z)=c_i\mathcal Q_z(\xi_i),\qquad
 \mathcal Q_z=\mathcal Q_0+z_1\mathcal Q_1+z_2\mathcal Q_2,
\end{equation}
with nonzero scalars $c_i$, five distinct finite real nodes $\xi_0,\ldots,\xi_4$, and a basis $\mathcal Q_0,\mathcal Q_1,\mathcal Q_2$ of binary quadratics. Ordering the five nodes cyclically on $\PP^1(\R)$, a quadratic $\mathcal Q_z$ lies in $\Delta$ precisely when the signs of $\mathcal Q_z(\xi_i)$ match those of $c_i$ up to simultaneous reversal. Equal signs yield a pentagon whose edges follow the cyclic node order; if the signs change, they do so in exactly two gaps, with adjacent gaps yielding a triangle and disjoint gaps a quadrilateral (see Appendix~\ref{app:s4-cusps}). In these coordinates, $\Psi$ equals $\sum_i b_i\log|\mathcal Q_z(\xi_i)|$ up to a constant target translation, and balance renders it independent of the projective scaling of $\mathcal Q_z$.

Set
\begin{equation}\label{eq:Pomega}
 P(t)=\prod_{i=0}^{4}(t-\xi_i),\qquad
 \omega_i=\frac1{P'(\xi_i)}.
\end{equation}
Let $\mathbf N=(p,q)$ be the unique polynomial vector of degree at most $4$ interpolating $\mathbf N(\xi_i)=b_i/\omega_i$. Because $\sum_i b_i=0$, the degree-$4$ term vanishes, so $\deg\mathbf N\le3$. By Appendix~\ref{app:s4-cusps}, the homogeneous cubics $p,q$ are coprime, and the symmetric divided determinant
\[
 K(t,x)=\frac{p(t)q(x)-p(x)q(t)}{t-x}
\]
parametrizes the critical conic $\mathcal C$ via the isomorphism $t\mapsto[K(t,X)]$. Moreover, for any quadratic tangent variation $R(X)$, the divided-kernel identity yields
\begin{equation}\label{eq:five-image-direction}
 \det\bigl(\mathbf N(t),d\Psi_{[K(t,X)]}(R)\bigr)
 =\sum_{i=0}^4 \omega_i(t-\xi_i)R(\xi_i)=0,
\end{equation}
because $(t-X)R(X)$ has degree at most $3$ and Lagrange interpolation at five nodes annihilates it. Away from the five form lines, $d\Psi$ has rank $1$ along $\mathcal C$ (rank $0$ would make $Q$ singular there), so the image tangent direction of $\mathcal C$ at $t$ is $[p(t):q(t)]$.

Write $K_i(t)=K(t,\xi_i)$ and choose an affine chart on $\PP^1$ in which all nodes and all intersections of $\mathcal C$ with the form lines are finite. Differentiating the critical image curve $\gamma(t)=\Psi([K(t,X)])$ and clearing the denominator $\prod_{i=0}^4 K_i(t)$ gives the polynomial vector numerator $\sum_i b_i K_i'(t)\prod_{\ell\ne i}K_\ell(t)$. Its degree-$9$ coefficient vanishes by $\sum_i b_i=0$, leaving degree at most $8$. By \eqref{eq:five-image-direction} and coprimality of $p,q$, this numerator is a polynomial multiple of $\mathbf N(t)$; since at least one component of $\mathbf N$ has degree $3$, the scalar factor $H_0(t)$ has degree at most $5$. Thus
\begin{equation}\label{eq:general-cusp}
 \gamma'(t)=\frac{H_0(t)}{\prod_i K(t,\xi_i)}(p(t),q(t)),
 \qquad\deg H_0\le5.
\end{equation}
Homogenizing $H_0$ to a binary quintic accounts for all common stationary points of $\gamma$ on $\mathcal C$ (including any at infinity), and by genericity these are precisely the ordinary cusps of the critical image, counted at their source parameters on $\mathcal C$.

\subsection{Rolle bounds and the exceptional pentagon}

We now apply two Rolle reductions—first from the fiber to the critical conic, and second along the critical conic—and combine them with boundary-residue and parity constraints to narrow down any configuration with $\nu>8$.

For each label $j\in\{0,\ldots,4\}$, consider the scalar projection
\begin{equation}\label{eq:Fj}
 F_j=\det(b_j,\Psi-c),
\end{equation}
which eliminates the $j$th logarithm from $\Psi$. On a regular level $\{F_j=0\}\cap\Delta$, consecutive points of the fiber $\Psi^{-1}(c)$ enclose a critical point of a complementary linear coordinate, hence an intersection with $\mathcal C$. Likewise, along $\mathcal C\cap\Delta$, consecutive zeros of $F_j$ enclose a stationary point of $F_j|_{\mathcal C}$ (including the cyclic gap on any closed component). Letting $\beta_j$ be the number of noncompact components of $\{F_j=0\}\cap\Delta$, $b$ the number of open arcs of $\mathcal C\cap\Delta$, and $I_j$ the number of stationary points of $F_j|_{\mathcal C}$ in $\Delta$, Rolle's theorem gives
\begin{equation}\label{eq:rolle-bound}
 \nu\le\beta_j+\#\{F_j=Q=0\}\le\beta_j+b+I_j.
\end{equation}
Projecting \eqref{eq:general-cusp} via $\det(b_j,\mathbf N(t))=-\omega_j(t-\xi_j)K_j(t)$ cancels the factor $K_j(t)$, yielding
\begin{equation}\label{eq:deleted-cusp}
 (F_j|_{\mathcal C})'(t)=
 -\frac{H_0(t)(t-\xi_j)}
 {P'(\xi_j)\prod_{i\ne j}K(t,\xi_i)}.
\end{equation}
The eight simple poles and the homogenized numerator give six projective stationary points counted with multiplicity: the five zeros of $H_0$ plus the extra point $p_j=[K(\xi_j,X)]$, which is the unique planar stationary point of $F_j$ and is simple by genericity (Appendix~\ref{app:s4-cusps}). Inside the chamber $\Delta$, this gives
\begin{equation}\label{eq:cusp-extra}
 I_j=\kappa+\eps_j,\qquad \kappa\le5,\qquad \eps_j\in\{0,1\},
\end{equation}
where $\kappa$ counts the chamber cusps (common stationary points) and $\eps_j=\mathbf1_{\{p_j\in\Delta\}}$ records whether $p_j$ lies in $\Delta$. As shown in Appendix~\ref{app:s4-generic}, a small label-dependent target shift makes the scalar and edge levels regular while preserving the selected fiber points.

Next, we bound $\beta_j$ and $I_j$ in \eqref{eq:rolle-bound} using boundary residues and exterior stationary points. For an actual edge $j$, let $k_j\in\{0,1,2\}$ denote the number of intersections of $\mathcal C$ with the open edge $j$. On the remaining actual edges, the residues $w_{ji}=\det(b_j,b_i)$ govern the divergence of $F_j$: a vertex between two such edges supports a finite-level end if and only if its two incident residues have opposite signs, while Rolle's theorem along the deleted open edge $j$ bounds the number of ends there by $k_j+1$. Letting $V_j$ count the sign changes of $w_{ji}$ along the chain of remaining actual edges and pairing the two ends of each noncompact component gives
\begin{equation}\label{eq:beta-hat}
 \beta_j\le\widehat\beta_j:=
 \left\lfloor\frac{V_j+k_j+1}{2}\right\rfloor.
\end{equation}
For a redundant label $j$, we set $k_j=0$ and let $V_j$ be the \emph{cyclic} sign-change count on the actual edges, yielding $\widehat\beta_j=V_j/2$ instead of \eqref{eq:beta-hat} (Appendix~\ref{app:s4-boundary}). Combining \eqref{eq:rolle-bound}, \eqref{eq:cusp-extra}, and \eqref{eq:beta-hat} gives, for every label $j$ and every regular target,
\begin{equation}\label{eq:uniform-fiber-budget}
 \nu\le \widehat\beta_j+b+\kappa+\eps_j.
\end{equation}

Every chamber admits at least one label $j$ with $k_j=0$: a triangle or quadrilateral has a redundant label, while a pentagon has an untouched edge by \Cref{prop:app-untouched-edge}. For any label with $k_j=0$, Appendix~\ref{app:s4-boundary} shows that $F_j|_{\mathcal C}$ has at least $\max\{0,2b-4\}$ stationary points outside $\Delta$. Subtracting these from the six projective stationary points leaves
\begin{equation}\label{eq:external-budget}
 \kappa+\eps_j\le6-\max\{0,2b-4\}\qquad(k_j=0).
\end{equation}
Together with $\kappa\le5$, this implies $b+\kappa\le\min(b+5,10-b)\le7$.

To refine this bound further, set $s_i=\sgn\det(b_i,b_{i+1})$ and $e_i=\mathbf1_{\{s_i=-1\}}$ in counterclockwise cyclic actual-edge order, and for a generic covector $\lambda\in\R^2$ write $\gamma_i=\lambda\cdot b_i$. As established in Appendix~\ref{app:s4-boundary} from the vertex signs of $Q$, the boundary winding number, and the stationary parity of $\lambda\cdot\Psi$ on $\mathcal C$, these quantities satisfy
\begin{equation}\label{eq:parity-data}
 \begin{split}
 k_i&\equiv e_{i-1}+e_i\pmod2,\\
 2\deg\Psi&=\sum_{\gamma_i\gamma_{i+1}<0}s_i,\\
 \kappa&\equiv b+1+\deg\Psi\pmod2.
 \end{split}
\end{equation}
In addition, in a pentagon the evaluation signs of the quadratic representing $p_j$ at the four remaining nodes yield two necessary conditions (Appendix~\ref{app:s4-screen}):
\begin{equation}\label{eq:pentagon-tests}
 \eps_j=1\Longrightarrow V_j=3,\qquad
 V_j=1\Longrightarrow k_j=0.
\end{equation}

Combining these ingredients forces any fiber with more than eight points into a single rigid geometry.

\begin{proposition}\label{prop:screening}
For admissible generic data, a regular fiber with more than eight points can occur only in a pentagon. In this case, the critical conic has $b=2$ chamber arcs with opposite common signs in a coherent quadratic parametrization, containing $\kappa=5$ cusps in total, and each form line meets the conic at two distinct real points. Moreover, after a suitable choice of target orientation, the signs of $\det(b_j,b_{j+r})$ for $r=1,2,3,4$ in cyclic edge order are $+,-,+,-$ for every $j$.
\end{proposition}

\begin{proof}
Set $L=\nu-b-\kappa$. Combining \eqref{eq:fiber-parity} with the third congruence in \eqref{eq:parity-data} shows that $L$ is odd, while \eqref{eq:uniform-fiber-budget} gives $L\le\widehat\beta_j+\eps_j$ for every label $j$. In a triangle or quadrilateral, \eqref{eq:small-chamber-budget} provides a label with $\widehat\beta_j+\eps_j\le2$, forcing $L\le1$ by oddness; since $b+\kappa\le7$, both chamber types satisfy $\nu\le8$.

Assume now that $\Delta$ is a pentagon. For each label $j$, the four nonzero residues $w_{ji}$ ($i\ne j$) sum to zero, so their sign-change count along the chain satisfies $V_j\in\{1,2,3\}$. Because the first and last residues in the chain have signs $s_j$ and $-s_{j-1}$, respectively, the edge parity in \eqref{eq:parity-data} implies $V_j+k_j\equiv1\pmod2$. Combining this parity with \eqref{eq:beta-hat} and \eqref{eq:pentagon-tests} yields the following table of possible values:
\[
 \begin{array}{c|c|c|c}
 k_j&V_j&\widehat\beta_j&\text{upper bound on }\widehat\beta_j+\eps_j\\\hline
 0&1&1&1\\
 0&3&2&3\\
 1&2&2&2\\
 2&3&3&4
 \end{array}
\]
By \Cref{prop:app-untouched-edge}, at least one edge has $k_j=0$, so the table and oddness of $L$ force $L\le3$.

Suppose $\nu>8$. Since $b+\kappa\le7$, we must have $L=3$, and hence $\widehat\beta_j+\eps_j\ge3$ for every label $j$. Inspecting the table shows that every label has $V_j=3$ (and even $k_j$), and every untouched edge ($k_j=0$) has $\eps_j=1$. Since $V_j=3$ means the four residues alternate in sign, the endpoints $s_j$ and $-s_{j-1}$ have opposite signs, so all $s_j$ agree. Orienting the target so that $s_j=+1$ for all $j$, the four residues $\det(b_j,b_{j+r})$ ($r=1,2,3,4$) have signs $+,-,+,-$ for every $j$. Taking a generic covector $\lambda$ close to $\det(b_j,\cdot)$, closing the chain through label $j$ adds one sign change to the three already present, so the degree formula in \eqref{eq:parity-data} yields $\deg\Psi=2$, and \eqref{eq:fiber-parity} implies that $\nu$ is even.

Now choose an untouched edge $j$ (so $k_j=0$ and $\eps_j=1$). Applying \eqref{eq:external-budget} gives
\[
 7\le\nu-3=b+\kappa\le b+5-\max\{0,2b-4\}=7-|b-2|.
\]
Therefore $b=2$, $\kappa=5$, and $\nu=10$. By transversality, the conic avoids the vertices and each open-edge intersection is an endpoint of one of the $b=2$ chamber arcs, so $\sum_j k_j=4$. Since every $k_j\in\{0,2\}$, the edge intersection counts are $(0,0,0,2,2)$ up to permutation. Finally, the conic-crossing argument in Appendix~\ref{app:s4-screen} proves that the two chamber arcs have opposite common signs and that all ten intersections of $\mathcal C$ with the five form lines are real.
\end{proof}

\subsection{Cubic models of the exceptional pentagon}\label{subsec:cubic-model}

We now pass from the combinatorial geometry of the exceptional pentagon in \Cref{prop:screening} to real projective normal forms for its cubic tangent map $T=p/q$.

Order the five nodes $\xi_0<\cdots<\xi_4$ increasingly in a finite affine chart on $\PP^1(\R)$; up to reversal and cyclic shift, this agrees with the cyclic edge order of the pentagon. For $i<j$, the definition $\mathbf N(\xi_i)=b_i/\omega_i$ gives
\[
 \det(b_i,b_j)=\omega_i\omega_j(\xi_i-\xi_j)K(\xi_i,\xi_j).
\]
Since the prefactor $\omega_i\omega_j(\xi_i-\xi_j)$ has sign $(-1)^{i+j+1}$, matching this with the alternating sign pattern of \Cref{prop:screening} shows that all off-diagonal kernel values $K(\xi_i,\xi_j)$ ($i\ne j$) share one common strict sign. Furthermore, by \Cref{prop:screening} each form line $L_i=0$ meets $\mathcal C$ in two distinct real points, so $K(\xi_i,X)$ has two distinct real roots by symmetry of $K$. Since $p_i=[K(\xi_i,X)]$ avoids $L_i=0$, we have $K(\xi_i,\xi_i)=(p'q-pq')(\xi_i)\ne0$, meaning $\xi_i$ is unramified for $T$ and distinct from both roots of $K(\xi_i,X)$. Consequently, every node value $T(\xi_i)$ has three distinct real preimages under $T=p/q$.

Because $T$ has degree $3$ and simple projective ramification, its Wronskian is a real quartic with simple roots: if $T$ has no real ramification, it is a three-sheeted covering of $\PP^1(\R)$; otherwise it has either two or four real ramification points. In the normalized models below, we write the cubic pair in target order $(q,p)$.

\begin{proposition}\label{prop:cubic-model}
An exceptional pentagon configuration admits a quadratic representation \eqref{eq:quadratic-lift} and real projective source and target changes for which the tangent map takes the normal form
\begin{equation}\label{eq:Tnormal}
 T(t)=\frac{p(t)}{q(t)}=\frac{t^3+at}{1+\beta t^2}.
\end{equation}
After an invertible linear target transformation and a target translation, the Gale map is represented by
\begin{equation}\label{eq:Phi-quadratic}
 \Phi(\mathcal Q)=\sum_{i=0}^4\omega_i\bigl(q(\xi_i),p(\xi_i)\bigr)
                         \log|\mathcal Q(\xi_i)|,
\end{equation}
which identifies the relevant fibers and preserves nondegeneracy. The parameters $(a,\beta)$ belong to
\begin{equation}\label{eq:model-list}
 (-1,\beta)\ \ (\beta<-1\text{ or }\beta>0),\qquad
 (1,\beta)\ \ (\beta>9),
\end{equation}
and all off-diagonal values $K(\xi_i,\xi_j)$ have one common strict sign, where
\begin{equation}\label{eq:Knormal}
 K(t,x)=\beta t^2x^2+t^2+x^2+(1-a\beta)tx+a.
\end{equation}
The possible node layouts are classified in Appendix~\ref{app:layouts}.
\end{proposition}

\begin{proof}
The coherent quadratic lift and real projective normalizations in Appendix~\ref{app:model} yield \eqref{eq:Tnormal}, the parameter list \eqref{eq:model-list}, and preservation of the common off-diagonal kernel sign. The positive scalars $c_i$ in \eqref{eq:quadratic-lift} shift the target by the constant $\sum_i b_i\log c_i$, and balance removes any dependence on the projective scaling of $\mathcal Q$. Hence the source and target transformations identify the fibers of $\Psi$ and $\Phi$ and preserve nondegeneracy.
\end{proof}

For the normal form \eqref{eq:Tnormal}, the divided determinant $K$ and the Wronskian $W$ satisfy
\begin{align}
 p(t)q(x)-p(x)q(t)&=(t-x)K(t,x),\label{eq:kernel-fiber}\\
 p'(t)q(t)-p(t)q'(t)&=W(t):=\beta t^4+(3-a\beta)t^2+a.\label{eq:Wronskian}
\end{align}
Thus, for a given $t$, the roots of $K(t,\cdot)$ are the other two parameters in the fiber of $T$ through $t$, while the roots of $W$ are the critical parameters of $T$. Viewing $W$ as a quadratic in $t^2$, its discriminant is $(a\beta-1)(a\beta-9)$. In \eqref{eq:model-list}, the family $(-1,\beta)$ with $\beta<-1$ is the unramified real three-sheeted covering, $(-1,\beta)$ with $\beta>0$ has two real critical points, and $(1,\beta)$ with $\beta>9$ has four real critical points.

\subsection{Excluding a ninth root}

We now show that none of the normal forms in \eqref{eq:model-list} can realize an exceptional pentagon with more than eight roots, thereby completing the proof of \Cref{thm:A}.

In the parametrization $t\mapsto[K(t,X)]$ of $\mathcal C$ (with $[1+\beta X^2]$ at $t=\infty$), write $\gamma(t)=\Phi([K(t,X)])=(\gamma_q(t),\gamma_p(t))$ in target order $(q,p)$. Substituting $H=-H_0/(a\beta-1)^2$ into \eqref{eq:general-cusp} yields
\begin{equation}\label{eq:gamma-prime}
 \gamma'(t)=-\frac{(a\beta-1)^2H(t)}{\prod_i K(t,\xi_i)}\,(q(t),p(t)),
 \qquad \deg H\le5.
\end{equation}
The five chamber cusps are the simple projective zeros of $H$. Projecting $\Phi$ by a covector $\lambda=(\lambda_1,\lambda_2)$ gives $F=\lambda\cdot\Phi$, whose derivative along $\mathcal C$ acquires the additional cubic factor $\lambda_1 q+\lambda_2 p$.

The following lemma transfers a bound on the critical-level intersections of such a scalar projection to a bound on the vector fiber.

\begin{lemma}\label{lem:scalar-transfer}
For any scalar projection $F=\lambda\cdot\Phi$ with nonzero node residues and any scalar-regular target $z\in\R^2$, the fiber cardinality satisfies
\begin{equation}\label{eq:scalar-to-vector-count}
 \#\Phi^{-1}(z)\le
 2+\#\{\mathcal Q\text{ in the chamber critical locus}:
                       F(\mathcal Q)=\lambda\cdot z\}.
\end{equation}
The same bound holds for any selected finite nondegenerate fiber set whenever the critical-level bound holds at all nearby regular scalar levels.
\end{lemma}

\begin{proof}
The first Rolle inequality in \eqref{eq:rolle-bound} applies to $F=\lambda\cdot\Phi$. Because all five node residues are nonzero, at most four vertices of the pentagon exhibit a residue sign change, giving at most four boundary ends and hence at most two noncompact components of $\{F=\lambda\cdot z\}\cap\Delta$ (Appendix~\ref{app:s4-boundary}). The second assertion follows by persisting the selected regular points under an arbitrarily small shift of $z$.
\end{proof}

When $\beta>0$, we will bound the right-hand side of \eqref{eq:scalar-to-vector-count} by $6$ by finding a cusp whose tangent value occurs only once in the chamber; projecting orthogonally to its image direction creates a double zero in $(F|_{\mathcal C})'$ and leaves at most four remaining extrema on the two arcs. To locate such cusps, we first count cusps in the outer region where $T$ has only a single real preimage.

\begin{lemma}\label{lem:exterior-cusps}
In an exceptional pentagon with $\beta>0$, let $r>0$ be the smallest positive critical point of $T$, and let $s>r$ be the simple outer preimage of $A=|T(r)|$. Set $U=(s,\infty)\cup\{\infty\}\cup(-\infty,-s)$ and $m_r=\#\{i:|\xi_i|>r\}$. Then
\begin{equation}\label{eq:exterior-cusps}
 \#\{\text{cusps in }U\}\ge\max\{0,|m_r-3|-1\},
\end{equation}
and every cusp in $U$ is the sole real preimage of its tangent value.
\end{lemma}

\begin{proof}
By \eqref{eq:Wronskian}, $A=|T(r)|$ is the maximum of $|T|$ over all real critical points. Hence for every $\lambda>A$, the fiber cubic $p-\lambda q$ has one simple real root $t>s$ (with $T'(t)>0$) and a complex conjugate pair of roots $z,\bar z$ with $\Im z>0$. Consequently, $K(t,X)=q(t)(X-z)(X-\bar z)$ is strictly positive at all five nodes. By odd symmetry of $T$, the same holds for $t<-s$, and at $t=\infty$ the companion quadratic is $q(X)=1+\beta X^2>0$. Thus every parameter in $U$ lies in the chamber and is the unique real preimage of its tangent value.

Write $P(X)=\prod_{i=0}^4(X-\xi_i)$. By balance, $\gamma_q(t)=2\sum_i\omega_i q(\xi_i)\log|z-\xi_i|$ up to an additive constant on $(s,\infty)$. Using the partial-fraction expansion of $q/P$ and differentiating $p(z)-\lambda q(z)=0$ with respect to $\lambda$ gives
\begin{equation}\label{eq:companion-phase}
 \frac{dz}{d\lambda}=\frac{q(z)}{(z-t)(z-\bar z)},\qquad
 \frac{d\gamma_q}{d\lambda}
 =2\Re\left(\frac{q(z)}{P(z)}\frac{dz}{d\lambda}\right)
 =\frac{1}{\Im z}\Im\left(\frac{q(z)^2}{(z-t)P(z)}\right).
\end{equation}
For the node tuple $X=(\xi_0,\ldots,\xi_4)$, the last expression has the sign of $\sin\phi_X$, where
\[
 \phi_X=2\arg q(z)-\arg(z-t)-\sum_{i=0}^4\arg(z-\xi_i),
\]
taking arguments in $(0,\pi)$ for $z-t$ and $z-\xi_i$. Set $\varepsilon=\sgn(a\beta-1)$. By Vieta's formulas on $p(X)-\lambda q(X)$, we have $2\Re z=(a\beta-1)t/q(t)$ and $|z|^2=\lambda/t$, which implies that $\arg q(z)$ has sign $\varepsilon$ and magnitude strictly less than $\pi$. As $t\downarrow s$, the conjugate companions coalesce at $\varepsilon r$; as $t\to+\infty$, we have $z\to\mathrm i/\sqrt\beta$ and $q(z)=p(z)/\lambda$ has limiting argument $\varepsilon\pi/2$. At both endpoints, $\arg(z-t)\to\pi$. Setting $R_X=\#\{i:\xi_i>\varepsilon r\}$ and $\Theta_X=\sum_i\arg(\mathrm i/\sqrt\beta-\xi_i)$, we obtain
\[
 \phi_X(s^+)=-(1+R_X)\pi,\qquad
 \phi_X(+\infty)=(\varepsilon-1)\pi-\Theta_X.
\]
Because $\Theta_X+\Theta_{-X}=5\pi$, the reflected phase $(2\varepsilon-7)\pi-\phi_{-X}(-t)$ continues $\phi_X$ continuously through $t=\infty$ onto $(-\infty,-s)$. The total phase change from $s^+$ through $\infty$ to $(-s)^-$ along $U$ is therefore
\[
 (2\varepsilon-5+R_X+R_{-X})\pi=\varepsilon(m_r-3)\pi,
\]
since $R_X+R_{-X}$ equals $m_r$ when $\varepsilon=1$ and $10-m_r$ when $\varepsilon=-1$.

Both endpoint phases are integer multiples of $\pi$, so the continuous phase crosses at least $\max\{0,|m_r-3|-1\}$ strictly intervening multiples of $\pi$ along $U$. At each finite crossing, \eqref{eq:companion-phase} and \eqref{eq:gamma-prime} (together with reflection on $t<-s$) force $H(t)=0$. At $t=\infty$, $\sin\phi_X(\infty)=0$ means $\Im P(\mathrm i/\sqrt\beta)=0$, which by \eqref{eq:app-cusp-leading} is precisely the vanishing of the homogenized quintic $H$ at infinity. By admissibility, every such zero is an ordinary cusp.
\end{proof}

We now apply \Cref{lem:exterior-cusps} and direct endpoint analysis to construct a qualifying scalar projection in every ramified normal form.

\begin{proposition}\label{prop:positive-kernel-projection}
In an exceptional pentagon, suppose either $a=-1$ with $\beta>0$, or $a=1$ with $\beta>9$. For either sign of the off-diagonal kernel, there exists a scalar projection with nonzero node residues for which every scalar level meets the two chamber critical arcs in at most six points in total.
\end{proposition}

\begin{proof}
It suffices to exhibit a cusp $c\in\mathcal C\cap\Delta$ whose tangent value $T(c)$ differs from all five node values $T(\xi_i)$ and has no other preimage in the chamber. Indeed, choosing a covector $\lambda$ annihilating the image direction $(q(c),p(c))$ produces a projection $F=\lambda\cdot\Phi$ with nonzero node residues (since $T(c)\ne T(\xi_i)$). By \eqref{eq:gamma-prime}, $(F|_{\mathcal C})'$ factors into $H$ and the binary cubic cutting out $T^{-1}(T(c))$. Because cusps avoid ramification, both factors have a simple zero at $c$, so their product has a double zero (and thus no sign change) at $c$. Since the other two preimages of $T(c)$ lie outside $\Delta$, only the remaining four cusps can be local extrema of $F$ on the two chamber arcs. On each arc, consecutive points of any scalar level enclose an extremum, yielding at most $4+2=6$ level points in total. (If $c=\infty$, the same argument applies with the homogenization of $q$, which has a simple zero at infinity.)

Every cusp in the outer region $U$ of \Cref{lem:exterior-cusps} qualifies automatically, because every node value $T(\xi_i)$ has three distinct real preimages. We examine the possible node layouts classified in Appendix~\ref{app:layouts}.

\emph{Case 1: Negative off-diagonal kernel.}
Here each increasing outer branch of $T$ contains at most one node. If at most one of the two outer branches is occupied, then $m_r\le1$ when $a=-1$; when $a=1$, reflecting the nodes to the positive axis and, if necessary, applying the model-preserving inversion $t\mapsto1/(\sqrt\beta\,t)$ leaves the lower increasing branch empty, so all five nodes exceed $r$ and $m_r=5$. In both subcases, $|m_r-3|\ge2$, so \Cref{lem:exterior-cusps} produces a qualifying cusp in $U$.

If instead both outer branches contain a node, order the nodes as $\xi_1<\cdots<\xi_5$ (after reflecting to the positive axis when $a=1$), so that $\xi_1$ and $\xi_5$ lie on the increasing outer branches. The common-negative chamber interval $I_-=\{t:K(t,\xi_i)<0\ \text{for all }i\}$ contains the three middle nodes (since the off-diagonal kernel is negative and $K(\xi_i,\xi_i)=q(\xi_i)^2T'(\xi_i)<0$ on the decreasing middle branch) and excludes $\xi_1$ and $\xi_5$, so $I_-\subset(\xi_1,\xi_5)$. By strict convexity of $K(t,x)$ in $x$, only an extreme node evaluation $K(t,\xi_1)$ or $K(t,\xi_5)$ can vanish at an endpoint of $I_-$. Because both extreme residues $q(\xi_i)/P'(\xi_i)$ are positive, $\gamma_q$ tends to $-\infty$ at both endpoints of $I_-$ (Appendix~\ref{app:branches}). Hence $\gamma_q$ attains an interior maximum at some $c\in I_-$, which is a cusp by \eqref{eq:gamma-prime} (as $q>0$). Its two companion roots $u,v$ satisfy $u<\xi_1<c<\xi_5<v$; thus the companion quadratics at $u$ and $v$ have roots $(c,v)$ and $(u,c)$, respectively, and both change sign between $\xi_1$ and $\xi_5$, placing $u$ and $v$ outside the chamber. Since admissibility excludes $c$ from the nodes and $u,v\notin[\xi_1,\xi_5]$, the cusp $c$ qualifies.

\emph{Case 2: Positive off-diagonal kernel.}
In the all-outer layout with $a=-1$, reflect if needed so that $\xi_i<-r$ for all $i$; with $a=1$, both normalized layouts already have $\xi_i>r$ for all $i$. In all of these subcases $m_r=5$, so \Cref{lem:exterior-cusps} supplies a qualifying cusp in $U$.

In the single remaining positive-kernel layout, we have $a=-1$ and $\xi_1<\cdots<\xi_4<-r<m=\xi_5<r$. Kernel positivity gives $T(\xi_i)<T(m)$ for $i\le4$. Let $u,m,w$ be the three real preimages of $T(m)$; monotonicity on the three branches of $T$ places them in the order $\xi_4<u<-r<m<r<w<s$. As $t$ increases from $w$ to $s$, its two companion roots move continuously from $u$ and $m$ to $-r$ inside $(\xi_4,m)$, so $K(t,\xi_i)>0$ for all $i$ throughout $(w,\infty)$. Just to the right of $w$, the simple pole of $\gamma_q$ from $K(w,m)=0$ gives $\gamma_q'(t)=\omega_5 q(m)/(t-w)+O(1)>0$. On $(s,\infty)$, the phase $\phi_X$ from the proof of \Cref{lem:exterior-cusps} starts at $\phi_X(s^+)=-2\pi$ (since $R_X=1$) and ends at $\phi_X(+\infty)=-2\pi-\Theta_X<-2\pi$; it therefore takes a value slightly below $-2\pi$, where \eqref{eq:companion-phase} gives $\gamma_q'<0$. By continuity, $\gamma_q'$ vanishes at some $c>w$, which is a cusp by \eqref{eq:gamma-prime}. If $c\le s$, each of its two companions has a companion quadratic with roots $c$ and a point in $(\xi_4,m)$, which takes opposite signs at $\xi_4$ and $m$ and hence lies outside the chamber; if $c>s$, its companions are nonreal. Finally, $T(c)>T(m)>T(\xi_i)$ for all $i\le4$, so $T(c)$ differs from all node values and $c$ qualifies.
\end{proof}

\begin{table}[!htbp]
\centering
\caption{Summary of the normal-form families for the exceptional pentagon (Proposition~\ref{prop:cubic-model}) and the mechanism ruling out a ninth root in each case.}
\label{tab:five-cases}
{\small\setlength{\tabcolsep}{5pt}%
\begin{tabular}{@{}lcll@{}}
\toprule
Normal form $(a,\beta)$ & Crit.\ pts & Kernel sign and node layout & Exclusion mechanism \\
\midrule
$(-1,\beta),\ \beta<-1$ & $0$ & Covering (all layouts) & $\kappa\le3<5$ (Appendix~\ref{app:covering}) \\
$(-1,\beta),\ \beta>0$ & $2$ & Negative, $\le1$ outer branch & Outer cusp in $U$ (\Cref{lem:exterior-cusps}) \\
$(-1,\beta),\ \beta>0$ & $2$ & Negative, both outer branches & Interior max of $\gamma_q$ on $I_-$ \\
$(-1,\beta),\ \beta>0$ & $2$ & Positive, all outer & Outer cusp in $U$ (\Cref{lem:exterior-cusps}) \\
$(-1,\beta),\ \beta>0$ & $2$ & Positive, $4$ outer $+$ $1$ middle & Pole/phase change on $(w,\infty)$ \\
$(1,\beta),\ \beta>9$  & $4$ & Negative, $\le1$ outer branch & Inversion $+$ outer cusp in $U$ \\
$(1,\beta),\ \beta>9$  & $4$ & Negative, both outer branches & Interior max of $\gamma_q$ on $I_-$ \\
$(1,\beta),\ \beta>9$  & $4$ & Positive (both layouts) & Outer cusp in $U$ (\Cref{lem:exterior-cusps}) \\
\bottomrule
\end{tabular}}
\end{table}

We can now complete the proof of \Cref{thm:A} (summarized across the normal-form cases in \Cref{tab:five-cases}). If a real-exponent five-monomial system in two variables had nine nondegenerate positive roots, they would persist at a regular target for admissible generic data by \Cref{prop:legal-generic}, and \Cref{prop:screening} would force an exceptional pentagon with five chamber cusps. By \Cref{prop:cubic-model}, its tangent map would either be a real three-sheeted covering or belong to one of the two ramified families in \eqref{eq:model-list}. However, the real triple covering admits at most three chamber cusps by Appendix~\ref{app:covering}, contradicting $\kappa=5$, while in both ramified families \Cref{prop:positive-kernel-projection,lem:scalar-transfer} bound the fiber size by $6+2=8$. Therefore
\begin{equation}\label{eq:upper-eight}
 N_{\R}(2,5)\le8.
\end{equation}
Combining \eqref{eq:upper-eight} with the explicit eight-root integer system constructed in \Cref{sec:attainment} gives
\[
 8\le N_{\Z}(2,5)\le N_{\Q}(2,5)\le N_{\R}(2,5)\le8.
\]
This proves \Cref{thm:A}.

\section*{Acknowledgements}
The authors acknowledge the use of GPT-6 Astra in mathematical development and reasoning of this paper.
Both GPT-6 Astra and Gemini 4 Neon were employed for manuscript drafting and polishing.
The authors are solely responsible for the final content, analysis, and conclusions.

\section*{Funding}
The authors were supported by grant 2023YFA1009401 from the National Key R\&D Program of China and grant 12171324 from the National Natural Science Foundation of China.

\bibliographystyle{amsplain}
\bibliography{references}

\makeatletter\enddoc@text\global\let\enddoc@text\@empty\makeatother

\clearpage
\appendix
\section{Proofs for the sharp five-monomial theorem}\label{app}
This appendix provides the details of the upper-bound argument in \Cref{thm:A}.
On the positive chamber $\Delta=\{L_i>0\}$ the Gale map is
$\Psi=\sum_{i=0}^4 b_i\log L_i$, with $\sum_i b_i=0$ and $\sum_iL_i=1$.
Write $Q=(\prod_iL_i)\det D\Psi$ for its cleared Jacobian and $\mathcal C$ for the projective conic $Q=0$. In the cubic-model analysis, $\mathcal Q_z$ denotes a quadratic representing a chamber point. Projective counts include infinity.

\subsection{Admissible perturbations and regular levels}\label{app:s4-generic}

We first establish the genericity and regularity conditions required for the two applications of Rolle's theorem. The perturbation argument also shows that any finite family of nondegenerate points is retained while these conditions are imposed.

Let $B\in\R^{5\times2}$ have rows $b_i$, and let $D\in\R^{5\times3}$ have the homogeneous coefficient rows of the affine forms. Admissible (legal) normalized data satisfy
\[
 \one^\top B=0,\qquad \one^\top D=(1,0,0).
\]
For a finite set $S$ of regular points of one fiber, the implicit-function
theorem in disjoint neighborhoods of the points gives a common
persistence neighborhood for the data $(B,D,c)$.

\begin{proposition}\label{prop:legal-generic}
Inside every such persistence neighborhood one can choose legal data
with pairwise independent Gale rows, independent triples of form rows,
a nonsingular critical conic transverse to the form lines, the separated
extra stationary points required below, ordinary cusps whose parameters
avoid ramification, and a cubic tangent map with simple projective
ramification. A regular vector target can then be chosen arbitrarily
close to $c$, still retaining $|S|$ nondegenerate points.
\end{proposition}
\begin{proof}
After clearing denominators, the required conditions are polynomial
nonvanishings on the legal affine space. Fix $p=t^3-t$, $q=1+(4/5)t^2$,
whose Wronskian $(4t^2-1)(t^2+5)/5$ has four simple projective zeros.
By \Cref{lem:app-cubic-fiber}, generic $P$ gives a squarefree $H_P$
avoiding those zeros and infinity. Take $P$ squarefree and disjoint from
the ramified fibers and the fiber through infinity. On any remaining
fiber $\{t,u,v\}$ the three evaluations of a quintic are independent.
Thus $P(t)=H_P(t)=0$ imposes two independent conditions by
\eqref{eq:app-cubic-fiber}, as does $P(t)=P(u)=0$. Allowing the fiber
to vary gives dimension at most $3+1=4$ in $\PP^5$ in either case.
Generic nodes therefore avoid the cusps and have distinct tangent values.

Monic quintics with five distinct real roots sufficiently close to $2$
form a nonempty Euclidean open set. Choose one in this generic locus.
Its kernel values $K(\xi_i,\xi_j)$ all have the sign of $K(2,2)\ne0$.
The coefficients of $K(t,X)$ in $X$ span the binary quadratics in $t$,
so they parametrize a smooth conic. The node fibers give simple,
disjoint pole quadratics, whose nonzero residues exclude cusps there.
The common kernel sign places the five distinct extra stationary
quadratics in the sum-one chart off the form lines. The simple
zeros of $H_P$ are ordinary cusps by the derivative test of Appendix~\ref{app:s4-cusps}.

With bars denoting averages over the nodes, set
\[
 b_i=\frac{(p(\xi_i),q(\xi_i))}{P'(\xi_i)},\qquad
 L_i=\tfrac15+u(\xi_i-\overline\xi)+v(\xi_i^2-\overline{\xi^2}).
\]
Interpolation and centering give the legal normalizations. Distinct
node values give independent Gale-row pairs, and the Vandermonde
determinants give independent form-row triples. The resulting
nonempty Zariski open meets every persistence neighborhood in a real
open set, where rational legal data may be chosen. Sard's theorem
then gives a nearby regular vector target.
\end{proof}

The two Rolle counts in \eqref{eq:rolle-bound} are finite also for real balanced rows.
Appendix~\ref{app:s4-boundary} bounds the noncompact components. Every compact level circle
contains an extremum of a complementary height and therefore meets
the critical conic. The conic meets the scalar level in finitely many points
by the second Rolle count and the nonzero numerator in Appendix~\ref{app:s4-cusps}.
When regular scalar or edge levels are needed, shift $c$ to $c+t(-b_{j,2},b_{j,1})$. This changes $F_j$ by $-t\|b_j\|^2$. Sard's theorem on the chamber and each relevant open edge permits a regular choice inside the persistence neighborhood defined above. Each label may use its own shift, since the upper estimates depend only on the fixed geometry.

\subsection{The critical conic and its cusp polynomial}\label{app:s4-cusps}

The quadratic representation of the five form rows gives a common
parametrization of the critical conic for triangular, quadrilateral
and pentagonal chambers. We use it to compute the scalar stationary
divisors needed in the boundary estimates.

Write $L_i(Z)=D_i Z$ for the homogeneous form rows. The five dual
points $[D_i]$ lie on a unique smooth real conic: a conic through
them exists by linear algebra, and no reducible conic can contain
them since no three are collinear. Uniqueness follows by B\'ezout.
Parametrize this conic over $\R$, taking infinity away
from the nodes. Thus, after a linear change of quadratic coefficients,
\[
 L_i(z)=c_i\mathcal Q_z(\xi_i),\qquad c_i\ne0,
\]
where the five nodes are finite and distinct. On the real chamber, $\Psi$ differs by a constant from
$\Phi(\mathcal Q)=\sum_i b_i\log|\mathcal Q(\xi_i)|$.
The chamber consists of the projective quadratics whose evaluation
signs agree with those of the $c_i$ up to simultaneous reversal.
At a projective node the sign is independent of its homogeneous
representative, since the change of scale is a positive square.

A gap is an open interval between consecutive nodes of $\PP^1(\R)$.
If all evaluation signs agree, each node defines an actual edge:
the square of a linear form vanishing at that node lies in its
relative interior. Two edges meet precisely at consecutive nodes,
since the quadratic vanishing at both takes opposite signs on the
two complementary intervals. This gives a pentagon in node order.
If the signs vary, they change in exactly two gaps $I,J$. A quadratic
in the chamber has one simple real root in each, and every pair
$(u,v)\in I\times J$ gives a chamber point. Its actual sides are
the distinct endpoints of these gaps: fixing one root at an endpoint
and varying the other in its gap realizes the corresponding side,
and every boundary zero arises in this way. Adjacent gaps give a
triangle. Disjoint gaps give a quadrilateral, with the endpoints of
each gap indexing opposite sides. In particular, the pentagonal
case admits a common choice of sign with all $c_i>0$.

Set $P(t)=\prod_i(t-\xi_i)$ and $\omega_i=1/P'(\xi_i)$.
The interpolation of $b_i/\omega_i$ at the five nodes has degree
at most three because $\sum_i b_i=0$. Write the resulting vector
as $\mathbf N=(p,q)$, so $b_i=\omega_i\mathbf N(\xi_i)$.

On the dense chart $\mathcal Q(X)=(X-u)(X-v)$ with distinct roots,
partial fractions give
\[
 \partial_u\Phi=\frac{\mathbf N(u)}{P(u)},\qquad
 \partial_v\Phi=\frac{\mathbf N(v)}{P(v)}.
\]
Dividing the determinant by the Jacobian of the change to
quadratic coefficients and clearing the denominators shows that
the critical conic is given by the symmetric divided determinant
\[
 K(u,v)=\frac{p(u)q(v)-p(v)q(u)}{u-v}.
\]
The identity extends to repeated and nonreal roots by homogenization.
The two homogeneous cubics $p,q$ are coprime. Otherwise a common
linear factor $\lambda$ contributes $\lambda(u)\lambda(v)$,
an evaluation linear form in the quadratic coefficients, as a
factor of the critical equation. This contradicts the smoothness
of the conic; proportional cubics contradict rank two.

At an ordinary three-point fiber of $T=p/q$, the companion
quadratic $K(t,X)$ has the other two fiber parameters as roots.
Hence $t\mapsto[K(t,X)]$ has image in the critical conic.
Its three homogeneous quadratic coefficients have no common zero,
by coprimality and independence of the cubic pair. The map is
nonconstant, and it pulls back a line to a divisor of degree two.
Since the image conic has degree two, the map has degree one
and is an isomorphism. The image direction follows from
\eqref{eq:five-image-direction}.

For $F=\lambda\cdot\Phi$, put $f=\lambda\cdot\mathbf N$.
Its residues are $a_i=f(\xi_i)/P'(\xi_i)$. Away from the form
lines one has
\begin{equation}\label{eq:app-stationary-factor}
 dF_{[\mathcal Q]}=0\quad\Longleftrightarrow\quad
 \mathcal Q\mid f\quad\text{as binary forms}.
\end{equation}
Indeed, stationarity means that for every quadratic variation $R$,
\[
 \sum_i\frac{f(\xi_i)R(\xi_i)}{\mathcal Q(\xi_i)P'(\xi_i)}=0 .
\]
Under the pairing with weights $1/P'(\xi_i)$, evaluations of linear
forms annihilate quadratic evaluations by interpolation. They span
the annihilator, which has dimension two. Hence the displayed
condition holds exactly when $f$ agrees with $\mathcal Q\ell$ at all
five nodes for some linear form $\ell$. Equality at the five nodes
implies equality of the cubics, also when $\mathcal Q$ has a repeated
or infinite root.

If $f$ has simple roots and $\mathcal Q$ divides $f$, choose a chart
with the two roots $u,v$ of $\mathcal Q$ finite. They are distinct,
so they are local coordinates after ordering. The two first derivatives
are $f(u)/P(u)$ and $f(v)/P(v)$. Thus the Hessian is diagonal with
nonzero entries $f'(u)/P(u)$ and $f'(v)/P(v)$, proving nondegeneracy
also for a conjugate pair by complexification.

For the critical image $\gamma(t)=\Phi(K(t,X))$, use the
factorization \eqref{eq:general-cusp}.
At each of the ten line intersections $\gamma'$ has a simple
pole with nonzero residue. Hence $H_0$ is nonzero there.
Homogenizing $H_0$ to degree five accounts for the zeros at
infinity, because $d\gamma$ is a differential. All common
stationary points are precisely these projective zeros.

For the normalized pencils, an ordinary fiber determines three
values of the cusp quintic at once.

\begin{lemma}\label{lem:app-cubic-fiber}
Let $p(t)=t^3+at$, $q(t)=1+\beta t^2$ and $a\beta\ne1$. Write
$H_P=-H_0/(a\beta-1)^2$ for the quintic associated to the monic node
polynomial $P$. On an ordinary finite fiber
$F(X)=p(X)-\lambda q(X)=(X-t)(X-u)(X-v)$, put
$s_z=q(z)^2/F'(z)$. Then
\begin{equation}\label{eq:app-cubic-fiber}
 H_P(t)=-\frac{q(t)^3F'(t)}{(a\beta-1)^2}
                  \bigl(s_uP(v)+s_vP(u)\bigr).
\end{equation}
The assignment $P\mapsto H_P$ extends to a linear isomorphism
of the space of binary quintics.
\end{lemma}
\begin{proof}
Factor $K(t,X)=q(t)(X-u)(X-v)$. Balance removes $q(t)$ from the
height, and the root differentials give
$d\gamma_q=q(u)\,du/P(u)+q(v)\,dv/P(v)$, also for nonreal companions
by complexification. Each root satisfies $dz/d\lambda=q(z)/F'(z)$.
Thus $d\gamma_q/d\lambda=s_u/P(u)+s_v/P(v)$. Using
$\prod_iK_i(t)=q(t)^5P(u)P(v)$ in the definition of $H_0$ proves
\eqref{eq:app-cubic-fiber} off the nodes, hence also at nodes by continuity.

Evaluate at two distinct ordinary finite fibers. On each triple put
$X_z=P(z)/s_z$. After division by the nonzero row factors, the
output at $t$ is $X_u+X_v$, and cyclically at $u,v$.
The resulting matrix has zero diagonal, unit off-diagonal entries
and determinant $2$. Evaluation at all six points identifies binary
quintics with $\C^6$, so the two triples define the asserted linear
isomorphism. It agrees with $H_P$ on monic polynomials with distinct
nodes, and \eqref{eq:app-cubic-fiber} extends to all quintics by linearity.
\end{proof}

For $F_j=\det(b_j,\Psi-c)$, the identity
$\det(b_j,\mathbf N(t))=-\omega_j(t-\xi_j)K_j(t)$ cancels $K_j$
when projecting \eqref{eq:general-cusp}, yielding \eqref{eq:deleted-cusp}.
There are eight simple poles and six zeros counted with
multiplicity, including the extra point $p_j=[K(\xi_j,X)]$.
For a formula that also describes the deleted edge, send $\xi_j$ to
infinity by a real projective change of source. In this chart let
$P_4(X)=\prod_{i\ne j}(X-\xi_i)$ and $w_{ji}=\det(b_j,b_i)$. The polynomial
\begin{equation}\label{eq:app-deleted-quadratic}
 g_j(X)=\sum_{i\ne j}w_{ji}\frac{P_4(X)}{X-\xi_i},
 \qquad g_j(\xi_i)=w_{ji}P_4'(\xi_i)\quad(i\ne j)
\end{equation}
has degree at most two by balance. Its homogenization represents
$p_j$. For every quadratic variation $R$, interpolation gives
\[
 \sum_{i\ne j}\frac{w_{ji}R(\xi_i)}{g_j(\xi_i)}
 =\sum_{i\ne j}\frac{R(\xi_i)}{P_4'(\xi_i)}=0 .
\]
The annihilator of quadratic evaluations at these four nodes has
dimension one, so $[g_j]$ is the unique planar stationary point
away from the four poles. The image-direction identity above gives
the same point $[K(\xi_j,X)]$ in the original chart. By Appendix~\ref{app:s4-generic}, $p_j$ avoids every form
line and $H_0(\xi_j)\ne0$, so the extra zero is simple. The fiber
cubic $\det(b_j,\mathbf N)$ has three simple projective roots:
$\xi_j$ is unramified since $K(\xi_j,\xi_j)\ne0$, and its two
companions are distinct by transversality to $L_j=0$.
The Hessian calculation above therefore applies at $p_j$.

Finally, the common roots are simple and the image direction
has nonzero derivative there under the generic conditions of Appendix~\ref{app:s4-generic}.
Locally write $\gamma'=a(t)v(t)$, with $v$ nonvanishing. At a
common root $t_0$,
\[
 \det(\gamma''(t_0),\gamma'''(t_0))
   =2a'(t_0)^2\det(v(t_0),v'(t_0))\ne0 ,
\]
which is the ordinary cusp criterion. Thus for the chamber
stationary counts,
\[
 I_j=\kappa+\eps_j,\qquad \kappa\le5,\qquad
 \eps_j=\mathbf1_{\{p_j\in\Delta\}}.
\]

\subsection{Boundary estimates and the exceptional pentagon}\label{app:s4-boundary}

\subsubsection{Boundary ends and exterior zeros}

The edge residues control both the ends of scalar levels and the
parity of their stationary counts on the conic.

Choose generic data and regular scalar and edge levels as in
Appendices~\ref{app:s4-generic}--\ref{app:s4-cusps}. Order the
$m\in\{3,4,5\}$ actual edges counterclockwise.

Fix $j$ and put $w_i=\det(b_j,b_i)$ for $i\ne j$. Then $w_i\ne0$ and
$\sum_{i\ne j}w_i=0$. Along a non-$j$ edge interior there is one
unbounded logarithm with nonzero coefficient, so a finite scalar
level cannot have an end there. At a vertex not incident to edge
$j$, choose the two incident forms as local coordinates $x,y>0$.
There
\[
 F_j=w_r\log x+w_s\log y+R(x,y),
\]
where $R$ extends smoothly to the vertex. The coordinate change in the proof of \Cref{lem:ends-common} takes a simple form here.
For the level $F_j=\ell$, keep $x$ and set
$Y=y\exp((R(x,y)-\ell)/w_s)$. This local diffeomorphism preserves
both axes and reduces the level to $Y=x^{-w_r/w_s}$. Thus the vertex
has exactly one positive half-branch if $w_rw_s<0$, and none if
$w_rw_s>0$. At a vertex incident to
$j$, deletion of the $j$th logarithm leaves one nonzero divergent
logarithm, so no finite-level end is possible there.

If $j$ is an actual edge, choose local coordinates $x=L_j$ and $t$
along that edge, and write $\Psi=b_j\log x+R(x,t)$. Then
\[
 \det(\Psi_x,\Psi_t)
 =x^{-1}\det(b_j,R_t)+\det(R_x,R_t),
 \qquad (F_j)_t=\det(b_j,R_t).
\]
Consequently, on the edge interior, $Q$ and $(F_j)_t$ differ by a
nowhere-zero factor. If the conic meets that edge in $k_j$ points,
the edge restriction has $k_j$ stationary points and any regular
finite level has at most $k_j+1$ intersections there.

Delete $j$ from the actual-edge cycle and let $V_j$ be the number of
sign changes of the remaining weights in the resulting chain.
Exactly these sign-changing vertices are eligible for the vertex
ends counted above. Hence there are at most $V_j+k_j+1$ boundary
ends. A noncompact component of the regular level is an embedded
copy of $\R$, and both of its ends leave compact subsets of
$\Delta$. Each end must approach one of the finitely many local
branches just described. Each such local branch accommodates at
most one end. Therefore
\[
 \beta_j\le
 \left\lfloor\frac{V_j+k_j+1}{2}\right\rfloor.
\]
This argument also proves that the number of noncompact components
is finite. Compact components are circles and contribute no end.
If $j$ is redundant, $L_j$ is strictly positive on
$\overline\Delta$. Indeed, a zero at a vertex would make three form
lines concurrent, whereas a zero in an edge interior would either
cut the chamber or make two form lines coincide. There are then
no $j$-edge ends. The preceding vertex argument gives
\[
 k_j=0,\qquad
 \beta_j\le\frac12
 \#\{\text{cyclic sign changes of actual-edge weights}\}.
\]
The cyclic sign-change count is even.

Choose a homogeneous quadratic parametrization $X$ of $\mathcal C$
and put $P_i=L_i^{\mathrm h}\circ X$. These are real homogeneous
quadratics on $\PP^1$. On the real projective parameter circle,
use unit representatives; the quadratic lift is unchanged by the
antipodal identification. At a chamber point all five $P_i$ have
the same sign. The scalar expression
\[
 \widetilde F_j=\sum_{i\ne j}w_i\log|P_i|-\det(b_j,c)
\]
is independent of a common homogeneous rescaling, because
$\sum w_i=0$. Its differential agrees with $d(F_j|_{\mathcal C})$
in the chamber and is smooth across a zero of $P_j$.

Fix a label with $k_j=0$. For $b\ge1$ the chamber occupies
$b$ open intervals of the projective circle. Their $2b$ endpoints
are zeros of the four retained quadratics $P_i$, $i\ne j$, which
have at most eight real zeros in total. There are therefore at
most $8-2b$ further retained zeros in the complementary intervals.

On the chamber side of either endpoint of a complementary interval,
the four retained forms have the same sign, so their product is
positive. Each endpoint flips the sign of that product. The interior
retained zeros must therefore come in even number, and at most
$(8-2b)/2$ complementary intervals contain any. In an interval with
no interior retained zeros, the endpoints must have the same label.
Otherwise exactly two of the four signs would flip between the two
chamber sides, which is incompatible with the forms having the same
sign on each side. The scalar height $\widetilde F_j$ tends to the
same infinite limit at the two endpoints and is smooth in the
interval, including at zeros of $P_j$. This supplies an exterior
stationary point in each such interval. Thus at least
$\max\{0,2b-4\}$ of the six projective stationary points lie outside
the chamber, proving \eqref{eq:external-budget}. For $b=0$ the
inequality follows from the total count of six.

\begin{proposition}\label{prop:app-untouched-edge}
In an admissible generic pentagon at least one edge is disjoint
from the critical conic.
\end{proposition}
\begin{proof}
Use the quadratic representation of Appendix~\ref{app:s4-cusps} with positive evaluation
scalars. On each chamber arc the five $K_i(t)=K(t,\xi_i)$ have common sign.
Each $K_i$ vanishes at the two companions of $\xi_i$ under $T=[p:q]$.
These zeros are simple and disjoint by Appendices~\ref{app:s4-generic}--\ref{app:s4-cusps}, and pairwise
independence of the Gale rows gives distinct node values $T(\xi_i)$.
Symmetry of the binary kernel gives $\sgn K_i(\xi_j)=\sgn K_j(\xi_i)$.

For $b\le2$, the $2b$ arc endpoints meet at most four edges.
Suppose $b\ge3$. A gap between arcs of opposite signs uses at least
five zeros, and one between arcs of the same sign uses at least two.
If both signs occurred, the circle would have two sign-changing gaps
and at least one further gap, requiring more than ten zeros.
Thus all the chamber arcs have the same sign $\sigma$.

Each nonempty $I_i=\{t:\sigma K_i(t)<0\}$ is an open interval
bounded by the two companions of $\xi_i$. The components of their
union are the $b$ open gaps between chamber arcs. Fix such a component
$U$ and lift $T$ on its closure to a real angle $\theta$ of period $\pi$.
The endpoint values of $\theta$ on each $I_i\subset U$ are equal.
Indeed, a nonzero difference in $\pi\Z$ would make $T(I_i)$
contain every value other than $T(\xi_i)$. Choose $I_j,I_k$ in two
distinct other components. The two companions of $\xi_j$ lie outside
$I_i$, so a preimage of $T(\xi_j)$ in $I_i$ must be $\xi_j$.
Likewise $\xi_k\in I_i$. Symmetry then gives
$\xi_i\in I_j\cap I_k$, which is impossible.

Rolle's theorem supplies a ramification point in each $I_i$.
If $U$ contains just one, the lift is strictly monotone on each
side of it. All $I_i\subset U$ straddle this point with endpoints
at equal height. Such intervals are nested, since equal-height
endpoints move in opposite directions on the two branches.
The largest interval therefore supplies both endpoints of $U$.
Thus a component with two distinct endpoint labels contains at
least two ramification points. Each touched label occurs at a
component endpoint. Summing over the disjoint components bounds the
number of touched labels by the number of distinct real zeros of the
homogeneous Wronskian, a nonzero quartic. Thus at most four edges
are touched.

\end{proof}

\subsubsection{Degree and parity}

Use the boundary expansions from the properness argument in \Cref{subsec:five-gale}. On a curve close to the boundary the image direction tends to $-b_i$ along edge $i$. At a vertex the two divergent terms lie in the pointed cone between $-b_i$ and $-b_{i+1}$. The bounded remainder can be removed by homotopy there, so the connecting arc is the short oriented turn. Put
\[
 s_i=\sgn\det(b_i,b_{i+1}),\qquad
 e_i=\mathbf1_{\{s_i=-1\}}.
\]
For a covector $\lambda$ with $\gamma_i=\lambda\cdot b_i\ne0$,
a connection crosses the line $\lambda=0$ precisely when
$\gamma_i\gamma_{i+1}<0$, and its signed crossing contribution is
$s_i$. A complete direction turn crosses a line twice with sign,
so
\[
 2\deg\Psi=\sum_{\gamma_i\gamma_{i+1}<0}s_i.
\]
Redundant forms contribute bounded terms near the boundary and
are not included in this cycle.

At the vertex between actual edges $i,i+1$, the Cauchy--Binet
formula for $Q$ leaves just their term. Their inward normals have
positive oriented determinant in counterclockwise edge order,
and the other forms are positive. The sign of $Q$ at that vertex
is therefore $s_i$. Transverse edge intersections change this
sign one at a time, giving
\[
 k_i\equiv e_{i-1}+e_i\pmod2.
\]

Put $H=\lambda\cdot\Psi$ and $a_i=\lambda\cdot b_i$.
Choose $\lambda$ generically so that the fiber cubic
$f=\lambda\cdot\mathbf N$ has simple zeros, disjoint from the
nodes and the cusp parameters. Let $r$ count the planar stationary
points of $H$ in the chamber. By Appendix~\ref{app:s4-cusps} they are the chamber quadratic
divisors of $f$, each parametrized by the remaining linear factor.
The derivative of $H$ on the conic has numerator $fH_0$, so its
zeros in the chamber are these $r$ points and the $\kappa$ cusps,
all simple.

On an oriented open conic arc with endpoint labels $i,j$, the
derivative of $H$ has sign $\sgn a_i$ at the left and $-\sgn a_j$
at the right, by the logarithm of a simple zero. It therefore has
an odd number of zeros exactly when the two residues have the same
sign. A closed component has an even number. Summing, with
$\eta_i=\mathbf1_{\{a_i<0\}}$, gives
\[
 \kappa+r\equiv b+\sum_i\eta_i k_i\pmod2.
\]

To compute $r$, let $n_I$ count the real roots of $f$ in node gap
$I$, and let $v$ count the cyclic sign changes of $a_i$ on the
actual edges. In a pentagon the quadratic divisors give
$r=(3-\sum_I n_I)/2+\sum_I\binom{n_I}{2}$. Their signed Hessian
indices sum to $1-v/2$. Indeed, a conjugate pair contributes $-1$:
in its upper-half-plane root coordinate $H$ is the real part of a
holomorphic function and its critical point is nondegenerate. In a
real gap the slopes of $f/P$ at its simple zeros alternate in sign.
By the diagonal Hessian in Appendix~\ref{app:s4-cusps}, the sum of their pairwise sign
products is $-\lfloor n_I/2\rfloor$. The signed count is therefore
\[
 -\frac{3-\sum_I n_I}{2}-\sum_I\lfloor n_I/2\rfloor
   =\frac{\#\{I:n_I\text{ is odd}\}-3}{2}=1-\frac v2.
\]
For the last equality, choose a chart in which the gap is bounded.
The one-sided signs of $f/P$ at its ends are $\sgn a_i$ and
$-\sgn a_j$, so the endpoint residues have opposite signs precisely
when $n_I$ is even.

In a two-gap chamber the exact count is $r=n_In_J$. Write the gap
endpoints as $(i,j),(k,l)$ and $d_i=\sgn a_i$. On the first gap
the sum of the slope signs is half the difference of the terminal and
initial signs of $f/P$, or $-(d_i+d_j)/2$. Taking the product for the
two gaps gives the signed count $(d_i+d_j)(d_k+d_l)/4=1-v/2$.
Indeed, the quadrilateral edge order is $i,k,j,l$. For adjacent gaps
take $j=k$, with triangle edges $i,j,l$. The identity in each case
follows by writing a sign-change indicator as $(1-d_i d_j)/2$.
These index calculations apply also to a gap through infinity by
choosing a bounded chart for each root coordinate.

Thus $r\equiv1-v/2\pmod2$. The edge and degree formulas above give
\[
 \sum_i\eta_i k_i\equiv\sum_i e_i(\eta_i+\eta_{i+1})
       \equiv v/2-\deg\Psi\pmod2,
\]
since $v/2-\deg\Psi$ counts the negative turns at sign-changing
vertices. Substituting into the arc count proves
\[
 \kappa\equiv b+1+\deg\Psi\pmod2
\]
for all real Gale rows.

\subsubsection{Chamber bounds and conic crossings}\label{app:s4-screen}

Use the four-node chart of \eqref{eq:app-deleted-quadratic}, with
$\xi_j$ at infinity. In a pentagon the four finite nodes occur in
the deleted-side chain order, up to reversal, by Appendix~\ref{app:s4-cusps}. Their four
$P_4'$ values alternate in sign. Hence the values
$g_j(\xi_i)=w_{ji}P_4'(\xi_i)$ change sign exactly $3-V_j$ times.
If $\eps_j=1$, these evaluations have the same sign by the
pentagon description, giving the first implication in \eqref{eq:pentagon-tests}.

On side $j$ one root of $\mathcal Q$ is at infinity. The other, $x$,
ranges over the exterior projective gap of the four finite nodes,
since the four evaluations must have a common sign. On its finite
part the derivative of $F_j$ along the side is
\[
 \sum_{i\ne j}\frac{w_{ji}}{x-\xi_i}=\frac{g_j(x)}{P_4(x)}.
\]
In the chart $z=1/x$ its differential is
$-z^2g_j(1/z)\,dz/\prod_{i\ne j}(1-\xi_i z)$, so its zeros on the
whole side are projective zeros of $g_j$. By Appendix~\ref{app:s4-boundary} these are the
$k_j$ conic intersections. At least $3-V_j$ roots lie in the three
bounded gaps between the four nodes, one for each sign change.
Since $g_j$ is quadratic, $k_j\le V_j-1$, giving the second
implication in \eqref{eq:pentagon-tests}.

In a triangle, the three actual-edge weights have at most two cyclic
sign changes. A redundant label therefore has $\widehat\beta_j\le1$,
so $\widehat\beta_j+\eps_j\le2$. In a quadrilateral label the redundant
form $4$, so $k_4=0$. The same bound holds at a suitable actual label.
For an actual label $j$, the chain of other actual edges has
length three, so $V_j\le2$ and $\widehat\beta_j\le2$.
By the gap description in Appendix~\ref{app:s4-cusps}, the cyclic node evaluation signs
are $+,+,-,-,-$ after relabeling and a common sign choice.
The middle negative node is redundant. Delete the first positive
node. If $\eps_j=1$, the four values of $g_j$ have signs
$+,-,-,-$ up to a common sign. By \eqref{eq:app-deleted-quadratic}
the weights then have signs $+,+,-,+$ up to a common sign.
The three remaining actual weights agree, so $V_j=0$ and
$\widehat\beta_j\le1$. If $\eps_j=0$, the general bound
$\widehat\beta_j\le2$ suffices. Thus in both chambers,
\begin{equation}\label{eq:small-chamber-budget}
 \min_j(\widehat\beta_j+\eps_j)\le2.
\end{equation}

For the remaining pentagon, use the two chamber arcs, the five
cusps, the edge counts $(0,0,0,2,2)$ up to order, and the fact that
$\eps_j=1$ at each untouched edge, as established in the proof of
\Cref{prop:screening}.
Parametrize the real projective conic by homogeneous quadratics
on $\mathbb{RP}^1$. Each form has zero or two simple real zeros
there, and its sign changes at each zero. A parameter belongs
to the chamber precisely when the five form values have a common
sign. The two chamber gaps split the cyclic sequence of crossings
into two blocks, each beginning and ending with a touched label.
There is no chamber gap strictly inside either block. For a label
$j$ with $k_j=0$, the five chamber cusps and its additional
stationary point exhaust the six stationary zeros of its projection.
After removing the occurrences of $j$ from either block, consecutive
labels must therefore have opposite $w_{ji}$ signs. Indeed, poles
with equal residue signs would force an exterior stationary point
in the interval between them, which contains no chamber gap.

If the two chamber gaps had the same common sign, every label
would occur an even number of times in each block. Both blocks
have at least two crossings (a single crossing cannot connect
two chamber gaps), and their four endpoint occurrences are exactly
the four occurrences of the touched labels. Evenness consequently
forces each block to begin and end with the same touched label.
Deleting any untouched label preserves the even length of the
block and retains both endpoints. Alternating signs on an even
sequence give opposite endpoint signs, impossible for identical
endpoint labels. Thus the two chamber gaps have opposite common
signs. Each label occurs an odd number of times in each block.
Since there are at most two occurrences of any label on the
whole conic, each block contains every label exactly once. In
particular, all ten intersections are real.

\subsection{Normal forms for the cubic tangent map}\label{app:model}

We classify the cubic tangent maps of the exceptional pentagon
in \Cref{prop:screening}.

\subsubsection{The positive quadratic lift}
In the pentagon, Appendix~\ref{app:s4-cusps} allows a common sign choice with $c_i>0$ in
$L_i(z)=c_i\mathcal Q_z(\xi_i)$. Even if the dual conic is a
hyperbola in the chart at a chamber point $z_*$, its two branches
are distinguished by the sign of $\mathcal Q_{z_*}$, which is the
same at every node. The common-sign quadratics therefore give the
original chamber on the sum-one section. The factors $c_i$ contribute
only the target translation $\sum_i b_i\log c_i$.

\subsubsection{Projective changes and real normal forms}
\label{app:normalforms}
A source change $\xi_i=f(\eta_i)=(\alpha\eta_i+\beta_0)/(\gamma\eta_i+\delta)$, with $\Delta=\alpha\delta-\beta_0\gamma\ne0$, obeys
\[
 P_\xi'(\xi_i)=\frac{\Delta^4P_\eta'(\eta_i)}
 { (\gamma\eta_i+\delta)^3\prod_j(\gamma\eta_j+\delta)}.
\]
Consequently the new cubic vector must be
\[
 \mathbf N_{\rm new}(t)=
 \frac{\prod_j(\gamma\eta_j+\delta)}{\Delta^4}
 (\gamma t+\delta)^3\mathbf N_{\rm old}(f(t)).
\]
The quadratic representative changes by
$\mathcal Q_{\rm new}(t)=(\gamma t+\delta)^2\mathcal Q_{\rm old}(f(t))$.
The weights $c_i$ are divided by the same nonzero squared denominator at each node. Positivity is therefore preserved, even when different M\"obius denominators have different signs. An invertible target matrix acts on both the cubic vector and the target of the logarithmic map. The divided determinant transforms by one nonzero constant and the
squared source factors at its two arguments, as follows by substituting
$f(u)-f(v)=\Delta(u-v)/((\gamma u+\delta)(\gamma v+\delta))$.
By homogeneity all off-diagonal signs still agree when a node is at infinity.

All ramification points are simple by \Cref{prop:legal-generic}.
In particular the polynomial model $t^3-t$ is excluded, since it
has local degree three at infinity.

Choose a real involution with two real fixed
points that interchanges critical points in pairs. With four real
points, send two cyclically adjacent ones to $0,\infty$. The others
$x,y$ have the same sign, so $t\mapsto xy/t$ works. With two real
points send them to $0,\infty$ and use $t\mapsto |z|^2/t$ for the
conjugate pair $z,\bar z$. With no real points, the upper-half-plane
points lie on a circle with real center $c$ and radius $R$, or on a
vertical line $\Re t=c$. Use respectively $t\mapsto c+R^2/(t-c)$ or
$t\mapsto2c-t$. These maps send each point to its conjugate.

Send the two fixed points to $0,\infty$. The involution is now $t\mapsto-t$
and its critical-point pairs give an even Wronskian with nonzero
constant and leading terms. For $p=\sum p_it^i$, $q=\sum q_it^i$,
the odd coefficients of $p'q-pq'$ are $2(p_2q_0-p_0q_2)$ and
$2(p_3q_1-p_1q_3)$. Thus the even and odd parts of the pencil each
span at most a line. Rank two gives one of each, and coprimality at
$0,\infty$ allows the normalization
\[
 T_{a,\beta}(t)=\frac{t^3+at}{1+\beta t^2},\qquad
 W(t)=\beta t^4+(3-a\beta)t^2+a .
\]
Write $m=a\beta$. Here $a\beta\ne0$ and $m=1$ would cancel a factor.
As a quadratic in $t^2$, $W$ has discriminant $(m-1)(m-9)$.
Two simple real critical points give one positive and one negative
root in $t^2$, hence $m<0$. Replacing $T(t)$ by $1/T(1/t)$ exchanges
$a,\beta$, so real scaling gives $a=-1,\ \beta>0$.

With no real critical points the map on the real projective line is a
covering. Its three-point fiber forces three sheets, so its zero and
pole fibers require $a,\beta<0$. For $0<m<1$ the quadratic has two
positive roots (positive sum and product), hence $m>1$. Scaling gives
$a=-1,\ \beta<-1$. Simplicity excludes $m=9$.

Four distinct real critical points require two positive roots in $t^2$.
Their product $a/\beta$, their sum $(m-3)/\beta$ and the discriminant
give either $a,\beta>0,\ m>9$ or $a,\beta<0,\ 0<m<1$.
In the latter case scale the source by $(a/\beta)^{1/4}$ and normalize
the cubic coefficient, giving $a=\beta=-h$ with $h=\sqrt m<1$.
Conjugating by $x\mapsto(x-1)/(x+1)$ gives $T_{c,c}$ with
$c=(3+h)/(1-h)>3$, by substitution. Finally, scaling the source by
$\sqrt a$ in the positive case gives $a=1,\ \beta>9$.

The positive-denominator cases have no three distinct real preimages of infinity, so infinity cannot be a node. In the normalized triple cover the kernel matrix has middle entry $1+\beta<0$ and negative definite outer block $\left(\begin{smallmatrix}-1&1\\1&\beta\end{smallmatrix}\right)$ in the basis $(1,t,t^2)$. Its diagonal sign is negative. The angle argument of Appendix~\ref{app:covering} shows that the common off-diagonal sign agrees with the diagonal sign. Since $K(0,\infty)=1$, these two parameters cannot both be nodes. If necessary the model inversion exchanges them and makes all nodes finite.

\subsubsection{Node layouts and the leading cusp coefficient}
\label{app:layouts}
For $a=-1$, $\beta>0$, let $r>0$ solve $\beta r^4+(\beta+3)r^2=1$, and put $s=(1+r^2)/(2r)$. The tangent map decreases on the middle interval and increases on the two outer intervals. With positive denominator,
\[
 \sgn K(x,y)=\sgn\frac{T(x)-T(y)}{x-y}.
\]
A common negative node kernel allows at most one node on each outer interval; at least three are middle nodes. A common positive kernel allows at most one middle node. It cannot occupy both outer intervals: a parameter on the actual common-negative critical arc would have to be between an occupied left node $x$ and right node $y$, with $T(t)<T(x)$ and $T(t)>T(y)$, whereas $K(x,y)>0$ forces $T(x)<T(y)$. Thus the positive-kernel alternatives are five nodes on one outer interval or four there and one in the middle. After reflection the strict ranges are $(-s,-r)$ and $(-r,r)$.

For $a=1$, $\beta>9$, the existence of a common-negative parameter implies that all nodes have the same sign: in
\[
 K(t,x)=\beta t^2x^2+t^2+x^2+(1-\beta)tx+1<0
\]
only the cross term can be negative. Reflect to make them positive. The same monotonicity argument gives at least three middle nodes for the negative kernel, and all nodes in one outer interval with at most one middle node for the positive kernel. The inversion $x\mapsto1/(\sqrt\beta x)$ exchanges the outer intervals while preserving the model class.

To compute the leading cusp coefficient, use the normalization
$H=H_P=-H_0/(a\beta-1)^2$ from
\Cref{lem:app-cubic-fiber}. Suppose $\beta>0$ and set
$z_0=\mathrm i/\sqrt\beta$. For $t\to+\infty$ the two
companions $u,v$ converge to $z_0,\overline z_0$, respectively.
With $\lambda=T(t)\sim t/\beta$, we have
$q(u)=p(u)/\lambda$ and $q(v)=p(v)/\lambda$. In particular,
\[
 t^2q(u)^2,\ t^2q(v)^2\ \longrightarrow\
 -\frac{(a\beta-1)^2}{\beta}.
\]
Factoring the three $F'$ terms in \eqref{eq:app-cubic-fiber}
and using $q(t)^3\sim\beta^3t^6$ gives
\begin{equation}\label{eq:app-cusp-leading}
 [t^5]H=-\beta^2\,\frac{P(\overline z_0)-P(z_0)}{z_0-\overline z_0}
       =\beta^{5/2}\Im P(z_0)=1-\beta e_2+\beta^2e_4 ,
\end{equation}
where $e_j$ is the $j$th elementary symmetric function of the nodes.

\subsection{Projection estimates on the critical arcs}\label{app:branches}

Order the nodes $x_1<\cdots<x_5$. Suppose $K(t,x)$ is strictly
convex in $x$, each $K(t,x_i)$ is quadratic in $t$ with positive
leading coefficient, and the negative intervals have a common
point. By convexity in $x$, their intersection is determined by
the two extreme nodes. At either endpoint one or both extreme
evaluations vanish and every interior evaluation is strictly
negative. If the two extreme logarithmic residues are positive,
the scalar height tends to $-\infty$ at both ends.

\subsubsection{The real triple covering has at most three chamber cusps}\label{app:covering}
Assume the cubic pencil of Appendix~\ref{app:s4-cusps} has no real ramification. Its
restriction to the real projective line is the three-sheeted
covering described in \Cref{subsec:cubic-model}.
Orient the target so that the angular lift $f$ is increasing. In a
source angle of period $\pi$, it satisfies $f(x+\pi)=f(x)+3\pi$.
For $x<y<x+\pi$ the sign of the homogeneous divided determinant,
up to one fixed orientation sign, is the sign of
\[
       \frac{\sin(f(y)-f(x))}{\sin(y-x)} .
\]
Indeed the source and target determinants give the two sines
times positive lengths. The diagonal sign corresponds to a small
positive separation. If the common off-diagonal sign were opposite
to it, each of the five consecutive angular separations would belong
to $(\pi,2\pi)$. Their sum is only $3\pi$. Thus every forward
separation of two nodes lies in $(0,\pi)\cup(2\pi,3\pi)$.

Put one node at lifted angle zero. If both intervals contain
nodes, the separation from the last in $(0,\pi)$ to the first in
$(2\pi,3\pi)$ exceeds $\pi$ and must exceed $2\pi$. Its
complement has length less than $\pi$ and contains all five nodes.
The same conclusion is immediate if one interval is empty.
By strict increase of $f$, the fibers through the two extreme
nodes of this arc interlace. In their cyclic order write them as $a,b,a',b',a'',b''$, with the
three interior nodes between $a$ and $b$. Send $b''$ to zero and
$a'$ to infinity in the source, with $0<a<b$. Then $b'=-c<a''=-d<0$.
Sending the values at $a,b$ to infinity and zero, respectively, and
normalizing the leading coefficient gives the covering $T=N/D_0$ with
\[
 N(z)=z(z-b)(z+c),\qquad D_0(z)=(z-a)(z+d),
 \qquad 0<a<b,\quad 0<d<c.
\]
Write $x_0=a<x_1<x_2<x_3<x_4=b$ for the nodes and put
$\Pi(z)=\prod_{i=0}^4(z-x_i)$. With the divided kernel $K$ of Appendix~\ref{app:s4-cusps},
the height corresponding to $D_0$ restricts to the critical conic as
\[
 F(t)=\sum_{i=1}^4 w_i\log|K(t,x_i)|,\qquad
 w_i=\frac{D_0(x_i)}{\Pi'(x_i)},\qquad
 K(t,x)=\frac{N(t)D_0(x)-N(x)D_0(t)}{t-x}.
\]
Indeed, $w_0=0$, and the other four weights are nonzero and sum to
zero by interpolation. The endpoint kernels are
\[
 K(t,a)=a(b-a)(a+c)(t+d),\qquad K(t,b)=(b-a)(b+d)t(t+c).
\]
Their signs agree only on $(-c,-d)$ and $(0,\infty)$, and
$K(\infty,a)=0$ in homogeneous coordinates.

The two finite residues of $T$ are negative and its polynomial part
has slope one, so $T'>0$ on each of the three sheets. For
$t\in(-c,-d)$, the value $T(t)>0$ has two other preimages
$u\in(0,a)$ and $v\in(b,\infty)$, both increasing with $t$.
Factoring $K(t,X)=D_0(t)(X-u)(X-v)$ gives $F(t)=G(u)+G(v)$, where
\[
 G(z)=\sum_{i=1}^4 w_i\log|z-x_i|,\qquad
 G'(z)=D_0(z)/\Pi(z).
\]
The quotient is positive at both preimages, so $F'(t)>0$ throughout
this arc.

On $(a,b]$ the value of $T$ increases from $-\infty$ to zero.
The two other preimages of $T(x_i)$, $1\le i\le4$, therefore satisfy
\[
 u_1<u_2<u_3<u_4=-c<-d<v_1<v_2<v_3<v_4=0.
\]
Since $K(t,x_i)=D_0(x_i)(t-u_i)(t-v_i)$, all five kernels are
positive for $t>0$ and
\[
 F'(t)=\sum_{i=1}^4w_i
     \left(\frac1{t-u_i}+\frac1{t-v_i}\right)
     =\int_0^\infty\frac{S(s)}{(t+s)^2}\,ds.
\]
Here $S(s)$ is the cumulative sum of the weights at the reflected
poles $-u_i,-v_i$ up to $s$. Integrating each step from its pole
to infinity gives the integral identity. In each reflected block
the partial sums before returning to zero are $w_4,\ w_4+w_3,\ -w_1$.
The first and last are positive since $D_0(x_i)>0$ for $i\ge1$
and $\Pi'(x_i)$ alternates in sign. Thus $S$ changes sign at most
twice in each block and never across the gap, for a total of at most four.

To pass from sign changes to zeros, let $S$ be a compactly supported
piecewise continuous function on $[0,\infty)$ that is nonzero on
an interval. Count sign changes across successive nonzero sign intervals,
ignoring isolated values. If there are $k$ changes, then
$J_m(t)=\int_0^\infty S(s)(t+s)^{-m}\,ds$ has at most $k$ positive
zeros counted with multiplicity, for every $m\ge1$. For $k=0$ the
integral has a strict sign. Otherwise choose a sign transition $s_0$.
Then
\[
 \frac{d}{dt}\big[(t+s_0)^mJ_m(t)\big]
 =m(t+s_0)^{m-1}\int_0^\infty\frac{(s-s_0)S(s)}{(t+s)^{m+1}}\,ds .
\]
The new density has one fewer sign change. Induction and Rolle's
theorem, counting the multiplicities at repeated zeros, prove the bound.

Taking $m=2$ gives at most four positive zeros of $F'$. By the
image-direction identity of Appendix~\ref{app:s4-cusps} the critical-image velocity is
$J(t)(N(t),D_0(t))$ in these coordinates. Here $J$ is analytic for
$t>0$ since the height derivatives are analytic there and $N,D_0$
are coprime. Thus $F'=D_0J$. The simple positive zero $a$ of $D_0$
accounts for one zero counted with multiplicity, leaving at most
three for $J$. Together with the strict sign on $(-c,-d)$, this
bounds the number of chamber cusps by three.

\end{document}